\pdfoutput=1
\documentclass[11pt]{article}
\usepackage[utf8]{inputenc}
\usepackage[T1]{fontenc}
\IfFileExists{lmodern.sty}{\usepackage{lmodern}}%
  {\PassOptionsToPackage{expansion=false}{microtype}}
\usepackage{amsmath,amssymb,mathtools,amsthm}
\mathtoolsset{showonlyrefs}
\usepackage{array,booktabs,graphicx,xcolor,float}
\usepackage{longtable}
\usepackage{microtype}
\usepackage[inline]{enumitem}
\usepackage{algorithm,algorithmic}
\makeatletter
\@ifclassloaded{elsarticle}{}{%
  \usepackage[authoryear,round,sort]{natbib}
  \usepackage{authblk}
  
  }
\makeatother
\makeatletter
\let\ejor@original@nmfmt\NAT@nmfmt%
\renewcommand*{\NAT@nmfmt}[1]{%
  \begingroup
  \ifNAT@swa\else\def\&{and}\fi
  \ejor@original@nmfmt{#1}%
  \endgroup}
\makeatother

\usepackage{geometry}
\usepackage{url}
\usepackage{hyperref}
\usepackage{doi}
\newtheorem{theorem}{Theorem}[section]
\newtheorem{definition}[theorem]{Definition}
\newtheorem{proposition}[theorem]{Proposition}
\newtheorem{lemma}[theorem]{Lemma}
\newtheorem{corollary}[theorem]{Corollary}
\newtheorem{assumption}[theorem]{Assumption}

\theoremstyle{definition}
\newtheorem{example}[theorem]{Example}
\newtheorem{remark}[theorem]{Remark}

\newcommand{\mP}{\mathcal{P}}
\newcommand{\mS}{\mathcal{S}}
\newcommand{\R}{\mathbb{R}}
\newcommand{\N}{\mathbb{N}}
\newcommand{\E}{\mathbb{E}}

\DeclareMathOperator*{\argmax}{arg\,max}
\DeclareMathOperator*{\argmin}{arg\,min}

\newcommand{\WS}{\mathrm{WS}}
\newcommand{\RP}{\mathrm{RP}}

\newcommand{\EEV}{\mathrm{EEV}}
\newcommand{\EVPI}{\mathrm{EVPI}}
\newcommand{\VSS}{\mathrm{VSS}}
\newcommand{\DRP}{\mathrm{DRP}}
\newcommand{\DEEV}{\mathrm{DEEV}}
\newcommand{\DWS}{\mathrm{DWS}}

\newcommand{\DDS}{\mathrm{DDS}}

\newcommand{\VDRS}{\mathrm{VDRS}}
\newcommand{\DVPI}{\mathrm{DVPI}}
\newcommand{\DVDI}{\mathrm{DVDI}}

\newcommand{\EG}{\mathrm{EG}}%

\title{The Value of Information and the Distributionally Robust Solution}
\author[1]{Kevin-Martin Aigner}
\author[1]{Martin Betz\thanks{Corresponding author: martin.betz@fau.de}}
\author[1]{Florian R\"osel}
\author[1]{Lars Weidner}
\affil[1]{Department of Data Science, Friedrich-Alexander-Universit\"at Erlangen-N\"urnberg, N\"urnberger Stra\ss{}e 74, 91054 Erlangen, Germany}
\date{December 23, 2026}
\begin{document}
\maketitle
\begin{abstract}
Distributionally robust optimization (DRO) minimizes the worst-case
expected cost over an ambiguity set. Solving it can be expensive, and
whether its decision improves on the nominal decision, which is optimal
for an estimated distribution, is unclear beforehand.
We ask how much replacing the nominal decision lowers its worst-case
expected cost, and how much knowing the true distribution is worth.
We formulate DRO versions of classical quantities of stochastic programming
and arrange them in a taxonomy by the information available. The amount by
which the worst-case expected cost of the nominal decision exceeds its
nominal cost decomposes into three nonnegative parts: the gain from
switching to the DRO decision, the gain from knowing the true distribution,
and a part caused by the ambiguity set alone.
Without solving the DRO problem, we bound the first part using stochastic
problems. The second part limits how tight these bounds can be. Using minimax
theorems and stochastic orders, we give conditions under which it vanishes,
so that a single stochastic problem has the same optimal value as the DRO
problem.
At a tolerance of 1 percent of nominal cost, our tests avoid a DRO solve
in 314 of 320 synthetic capacity planning runs and are faster in 288. On
published models, they avoid it in 158 of 162 unit commitment runs but are
faster in only 24. In facility location, they are faster in 13 of 26 runs,
including all six in which the DRO solve misses the tolerance within the
time limit.
\end{abstract}


\setcounter{tocdepth}{1}
\section{Introduction}%
\label{sec:introduction}

{Many decisions have to be made before the data that determine their cost
	are known. For example, a firm fixes capacity, stock, or facility locations
	\citep{snyder2006} before it observes demand. Further examples are dispatch in
	power systems \citep{aigner2022ccopf,ordoudis2021}, water allocation under climate uncertainty
	\citep{park2023}, and disaster management \citep{noyan2012}. A decision that
	ignores this uncertainty can perform poorly once the data are revealed, so the
	uncertainty has to be taken into account both when the decision is made and
	when it is evaluated.}

Two primary approaches address uncertainty in optimization:
	\emph{stochastic optimization} (SO) and \emph{robust optimization} (RO).
	In SO, uncertain parameters are modeled as random variables whose
	distribution is assumed to be known \citep{birge2011}.
	The decision is typically chosen to minimize the expected cost. Variants use
	chance constraints or risk measures instead, which we do not consider here.
	RO chooses the decision with the lowest worst-case cost over a given
	uncertainty set of possible realizations \citep{bental2009robust,gorissen2015}.
	It needs no information about the distribution and protects against
	every realization in the set, which can make its decisions conservative
	\citep{bertsimas2004}.

{In practice, the distribution is rarely known exactly, but some
	information about it is available.}
	It is often estimated from few
	observations or only partly specified.
	\emph{Distributionally robust optimization} (DRO) seeks a robust version of
	the SO problem under incomplete knowledge of the distribution
	\citep{delage2010,esfahani2018}.
	It replaces the single distribution by an ambiguity set, a set of
	distributions, and chooses the decision with the lowest worst-case expected
	cost over this set.
	{For overviews of the DRO literature, we refer to \citet{kuhn2025dro,rahimian2022}.}
	{Solving DRO problems can be computationally demanding, for instance if
	the ambiguity set is built from many scenarios or data points, which motivates
	approximations such as scenario reduction \citep{aigner2025scenred} or the
	restriction of Wasserstein transport to a common low-dimensional subspace
	\citep{betz2026transport}.}

{Compared with SO under an estimated distribution, DRO can be more expensive
	to solve and may lead to a different decision.
	Whether a more elaborate model pays off is a classical question in
	stochastic programming \citep{madansky1960,birge1982}.
	The expected value of perfect information (EVPI) is the expected saving from
	knowing the scenario before deciding, and the value of the stochastic solution
	(VSS) is the expected saving from solving the SO problem instead of the
	problem in which the scenario is replaced by its mean \citep{birge2011}.
	The exact computation of these quantities requires solving the SO problem.
	Therefore, bounds that avoid this solve were derived.
	Extensions of these quantities, including analogues of the EVPI for robust
	and distributionally robust problems, are reviewed in
	Section~\ref{sec:related-work}.
	We ask how much the DRO decision lowers the worst-case
	expected cost compared with the SO decision under the estimated distribution, and how
	much knowing the true distribution in advance is worth.}

\paragraph{Problem setting}
A decision $x\in X$ is taken before an uncertain scenario $s$ from a set
	$\mS$ of possible realizations occurs, and it incurs the cost
	$f(x,s)$.
	In two-stage problems, $f$ includes the cost of a recourse action taken once
	$s$ is observed \citep{birge2011}.
	We assume the costs to be finite for every decision and scenario, so the uncertainty affects the cost of a
	decision but not its feasibility.
	The true distribution $P^*$ of $s$ is unknown, and the nominal distribution
	$\hat P$ is an estimate of it, typically obtained from data.
	RO protects against every scenario in $\mS$, which then plays the role of
	the uncertainty set, and DRO uses an ambiguity set $\mP$ of distributions
	on $\mS$ that contains $\hat P$ and ideally also $P^*$.
	Stochastic optimization (SO), robust optimization (RO), and
	distributionally robust optimization (DRO) then read
	\begin{equation}\label{eq:so-ro-dro}
		\begin{aligned}
			\mathrm{SO}&:\ \inf_{x\in X}\E_{\hat P}[f(x,s)],\\
			\mathrm{RO}&:\ \inf_{x\in X}\sup_{s\in\mS}f(x,s),\\
			\mathrm{DRO}&:\ \inf_{x\in X}\,\sup_{P\in\mP}\E_P[f(x,s)].
		\end{aligned}
	\end{equation}
	We call a minimizer of SO the nominal decision and a minimizer of DRO the
	distributionally robust decision.
	We note that SO and RO can be interpreted as special cases of DRO.
	DRO reduces to SO if the ambiguity set contains only $\hat P$, and to RO if
	it contains all distributions on $\mS$.
	Since $\hat P\in\mP$, the worst-case expected cost of a decision lies between its
	expected cost under $\hat P$ and its worst-case cost over $\mS$.

Throughout, we make the following assumption.
\begin{assumption}[Standing assumption]
\label{ass:standing}
The data $X$, $\mS$, $\mP$, and $f$ of the three problems satisfy the
following conditions.
\begin{enumerate}[label=(\alph*),leftmargin=*,nosep] %
\item The feasible set $X$ is nonempty, $\mS$ is a measurable space, and the
	ambiguity set $\mP$ is a nonempty set of distributions on $\mS$ that
	contains $\hat P$ and does not depend on $x$.
\item The cost $f(x,s)$ is finite for every $x\in X$ and $s\in\mS$.
	Each $f(x,\cdot)$ and the envelope $v(s):=\inf_{x\in X}f(x,s)$ are
	measurable and integrable under every $P\in\mP$ and under $P^*$.
\item For every $x\in X$, the worst-case expected cost
	$\sup_{P\in\mP}\E_P[f(x,s)]$ is finite.
\item Minimizers over $X$ and worst-case distributions of a fixed decision
	$x$, that is, maximizers of $P\mapsto\E_P[f(x,s)]$ over $\mP$, exist
	wherever a result uses them.
\end{enumerate}
\end{assumption}

Ideally, the benefit of distributionally robust protection can be
assessed before the DRO problem is solved.
Such an assessment shows whether the nominal decision suffices, whether a
single stochastic problem attains the DRO optimal value, whether the DRO
problem has to be solved, or whether additional data can lower the optimal
worst-case expected cost.
In the following capacity example, each of these cases occurs after changes of the problem data.
This motivates the quantities and tests developed in this paper.

\subsection{A motivating example}%
\label{sec:capacity-example}

\begin{figure}[!htbp]
\centering
\includegraphics[width=0.94\linewidth]{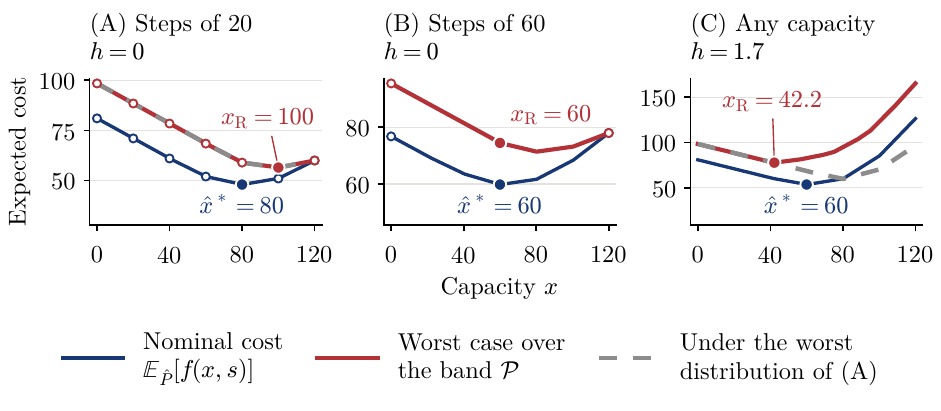}
\caption{Expected cost over the capacity $x$ in variants (A) to (C).
Blue: nominal cost $\E_{\hat P}[f(x,s)]$. Red: worst-case expected cost
$\DEEV(x)$ over the band $\mP$. Dashed grey: expected cost under the
distribution that is worst in~(A). In~(A) and~(B), open circles mark the feasible capacities, while filled circles mark the nominal
capacity $\hat x^*$ and the robust capacity $x_{\mathrm R}$. Variant~(D) uses
the objectives of~(C) with steps of 20 units.}%
\label{fig:capacity-objectives}
\end{figure}

A firm fixes its capacity $x\in[0,120]$ before it knows the demand
$s\in\{20,40,\ldots,120\}$ and pays
\[
f(x,s)=\underbrace{c\,x}_{\text{capacity}}
+\underbrace{(s-x)^+}_{\text{external supply}}
+\underbrace{h\,(x-s)^+}_{\text{unused capacity}},
\]
with $a^+=\max\{a,0\}$. Each unit of capacity costs $c$, each missing unit
is bought from outside at price $1$, and each unused unit costs a further
$h$.
The set $X\subseteq[0,120]$ of feasible capacities is either the set of
multiples of a step size $u$ or the whole interval.
From $N=20$ observations, the firm has the empirical distribution
$\hat P=(0,\allowbreak0.05,\allowbreak0.25,\allowbreak0.35,\allowbreak0.30,\allowbreak0.05)$.
Let the true but unknown distribution be
$P^*=(0.05,\allowbreak0.15,\allowbreak0.25,\allowbreak0.30,\allowbreak0.15,\allowbreak0.10)$.
The nominal capacity minimizes the expected cost under $\hat P$,
$\hat x^*\in\argmin_{x\in X}\E_{\hat P}[f(x,s)]$.
Since 20 observations are few, the firm also evaluates each capacity under
the worst-case distribution in a Kolmogorov--Smirnov (KS) band, whose distribution
functions differ from that of $\hat P$ by at most
$r_N=\sqrt{\log(2/\beta)/(2N)}=0.274$ for $\beta=0.1$.
For 20 independent observations from $P^*$, such a band contains $P^*$ with
probability at least $0.9$
(Appendix~\ref{app:data-driven-details}).
The distributionally robust capacity, or robust capacity for short, minimizes
this worst-case expected cost.
In symbols, the band is the set
\begin{equation}\label{eq:example-band}
	\mP=\Bigl\{P\in\Delta_6:\ \max_{1\le j\le 6}\bigl|F_P(j)-F_{\hat P}(j)\bigr|
	\le r_N\Bigr\},\qquad F_P(j)=\sum_{k\le j}P_k,
\end{equation}
where $\Delta_6$ is the probability simplex on the six demand values in
increasing order, and $\hat P\in\mP$.
The worst-case expected cost of a capacity $x$, the robust capacity $x_{\mathrm R}$, and
the guarantee are
\begin{equation}\label{eq:example-robust}
	\DEEV(x):=\sup_{P\in\mP}\E_P[f(x,s)],\qquad
	x_{\mathrm R}\in\argmin_{x\in X}\DEEV(x),\qquad
	\DRP:=\DEEV(x_{\mathrm R}).
\end{equation}
If $P^*\in\mP$, the expected cost of $x_{\mathrm R}$ under $P^*$ is at most
$\DRP$.
Section~\ref{sec:taxonomy} defines these quantities for general problems.
In the four variants below, the worst-case expected cost of the nominal capacity
exceeds its nominal cost by 23 to 54 percent, yet each variant calls for a
different course of action.
Figure~\ref{fig:capacity-objectives} plots the expected costs over the
capacity for variants (A) to (C).

\paragraph{(A) Solve one stochastic problem}
With $u=20$, $c=0.5$, and $h=0$, the nominal capacity is the empirical
median of 80 units.
Since a higher demand is always worse, a single distribution, known in
advance, is worst for every capacity. It shifts the mass $r_N$ to the highest demand
(Proposition~\ref{prop:ordered-costs} and Example~\ref{ex:dominating}).
The robust capacity of 100 units minimizes the expected cost under this distribution.

\paragraph{(B) Keep the nominal decision}
With $u=60$, $c=0.65$, $h=0$, and $N=25$ observations with
$\hat P=(0.04,\allowbreak0.12,\allowbreak0.28,\allowbreak0.24,\allowbreak0.16,\allowbreak0.16)$,
the nominal capacity of 60 units
already has the lowest worst-case expected cost, and a bound computed right after the
nominal solve proves this (Proposition~\ref{thm:rates}).
Since $h=0$, variant~(B) could also be solved like variant~(A), and it
serves only to illustrate the bound.

\paragraph{(C) Solve the distributionally robust problem}
If any capacity is allowed, $c=0.5$, and $h=1.7$, the nominal capacity drops to 60 units.
An unused unit now costs more than a missing one, so the worst demand is
low for a large capacity and high for a small one.
No distribution is worst for every capacity, and the robust capacity is
42.2 units.
Optimizing under the distribution of case~(A) would select 80 units, whose worst-case expected cost
exceeds the guarantee by 32 percent of the nominal cost (Section~\ref{sec:ggdd-known}).

\paragraph{(D) Consider the collection of additional data}
Restricting the capacity in~(C) to multiples of 20 changes the robust
capacity to 40 units.
{Knowing the distribution before deciding lowers the guarantee by at least
0.95, about 1.8 percent of the nominal cost, whichever distribution in the
band is true (Proposition~\ref{prop:dvdi-guaranteed}).}
This improvement of the guarantee is the value of distribution
information $\DVDI$ (Section~\ref{sec:taxonomy}).
Appendix~\ref{app:finite-batches} asks how much the firm should pay for
additional observations.

\medskip
The tests of Sections~\ref{sec:bounds-computation} and~\ref{sec:ggdd-zero} tell these four cases apart.

\subsection{Related work}%
\label{sec:related-work}

Classical comparisons of information and stochastic decisions are the
starting point of our taxonomy.
They order the wait-and-see value, the optimal value of the stochastic
problem, and the expected cost of the expected value solution, and measure
the differences by the EVPI and the VSS \citep{birge2011}.
Extensions address mean-value decisions \citep{maggioni2012,maggioniPflug2016},
multiple decision stages \citep{escudero2007,maggioni2014,maggioni2016},
risk aversion \citep{noyan2012}, and the choice of the distribution
\citep{maggioni2019}.
We carry this ordering over to ambiguity sets.

Values of perfect information have been extended to ambiguous distributions.
For finite comparison values and a common feasible set,
\citet{maggioni2025} define the distributionally robust value of
perfect information for the
ambiguity set of all distributions supported on the uncertainty set.
Expressed in costs, the value of perfect information of \citet{iskandar2026},
which uses lower expectations of benefits, equals this value.
For the set of all distributions on finitely many states,
\citet{drezner2001maxevpi} computes the largest EVPI over all distributions,
$\sup_{P\in\mP}\EVPI(P)$, and \citet{miklas2026} use this maximum to analyze
location models.
This maximum evaluates both costs under the same distribution, whereas the
distributionally robust value of perfect information compares worst cases,
which can occur under different distributions, and can exceed it
(Example~\ref{ex:strict}).

Our bounds assess a given decision before the distributionally robust
problem is solved.
In stochastic programming, sampling-based bounds estimate the optimality gap
of a candidate solution \citep{mak1999,bayraksan2006}, and
\citet{bayraksan2024} obtain bounds for distributionally robust
problems by fixing decisions from scenario subproblems.
Other comparisons quantify the nominal cost of protection
\citep{bertsimas2004,gotoh2025}, the sensitivity of the worst-case value to
the radius of the ambiguity set \citep{lam2016,bartl2021,blanchet2019},
reliability \citep{vanparys2021}, or conservatism \citep{tsang2025}.
Cutting-surface and decomposition methods for distributionally robust
problems alternate between a master problem over finitely many
distributions and a separation problem that finds a worst-case distribution
of the current decision
\citep{mehrotra2014cutting,bansal2018decomposition,luo2019decomposition}.
Our bounds use the same worst-case evaluations but solve only the unchanged
stochastic problem under one distribution at a time
(Section~\ref{sec:bounds}).

The gain from knowing the distribution before deciding is a minimax gap.
\citet{delage2019dice} study how randomized decisions can reduce risk
under distributional ambiguity. In our expected-cost setting with finite
$X$ and compact convex $\mP$, their gain over the distributionally robust
optimal value equals the gain from knowing the distribution before
deciding \citep{sion1958}.
\citet{sadana2023randomized} quantify this gain, the value of randomized
strategies, for risk-averse network interdiction problems.
{At risk level zero with the full probability simplex as the ambiguity set,
their gain equals the gain from knowing the distribution.}
See also \citet{iskandar2026} on
optimization order and randomization.
A distribution that is worst for every decision reduces the distributionally
robust problem to a stochastic one.
This principle appears in minimax stochastic programming
\citep{dupacova2001minimax,shapiro2002minimax}, which treats incomplete
distributional knowledge \citep{dupacova1987minimax}, and in moment-based
applications \citep{postek2018,vaneekelen2025,kuhn2025dro}.
We derive such distributions for ordered costs under Kolmogorov--Smirnov,
total-variation, and conditional value-at-risk (CVaR) sets and type-$\infty$
Wasserstein balls, using the usual
stochastic order \citep{shaked2007}.
Related newsvendor formulations under total-variation ambiguity are studied by
\citet{jiang2018riskaverse,rahimian2019newsvendor}.

When observations arrive over time, the ambiguity set shrinks and
distributionally robust solutions approach the stochastic solution
\citep{aigner2023overtime}.
Appendix~\ref{app:finite-batches} values additional observations by comparing
the expected saving of a batch with its cost, in the spirit of the expected
value of sample information \citep{heath2019samplesizes}.

\subsection{Contributions}%
\label{sec:contributions}

\begin{enumerate}[label=(\roman*),leftmargin=*] %
	\item {A taxonomy organizes comparison quantities for distributionally robust optimization
		and decomposes the difference between the worst-case expected cost and the nominal cost of the nominal decision
		(Section~\ref{sec:taxonomy}).
		The decomposition shows that this difference alone does not indicate
		whether a distributionally robust decision is worthwhile.
		It synthesizes existing comparisons
		\citep{birge2011,maggioni2025,iskandar2026}.}
	\item {Bounds on the gain from changing the nominal decision can be
		computed without a distributionally robust solve.
		The gain from knowing the true distribution before deciding limits how
		tight the bounds from stochastic problems can be.
		A margin condition gives a further test for retaining the nominal
		decision (Section~\ref{sec:bounds-computation}).}
	\item {Conditions for a zero distributionally robust value of
		distribution information (DVDI), the gain from knowing the true distribution
		before deciding, identify when one stochastic problem has the same
		optimal value as the distributionally robust problem.
		The analysis builds on \citet{shapiro2002minimax} and establishes what
		a positive DVDI implies for additional observations
		(Section~\ref{sec:ggdd-zero}).}
	\item A computational study applies the tests to a capacity test bed
		and to published instances from \citet{azema2027unit} and \citet{liu2022robust}.
		The study measures when the tests avoid a distributionally robust solve
		or save time. It also bounds the value of knowing the distribution
		(Section~\ref{sec:study-alt}).
\end{enumerate}%
\section{Comparison quantities}%
\label{sec:taxonomy}\label{sec:levels}

In stochastic programming, a solution can be assessed by quantities such as the wait-and-see value (WS), the expected value of perfect information (EVPI), and the value of the stochastic solution (VSS).
This section recalls the definitions and introduces analogous quantities for distributionally robust optimization, building on~\citet{maggioni2025} and~\citet{iskandar2026}. Section~\ref{sec:Importance} shows how they relate.

\subsection{Definitions}%
\label{sec:definitions}

We first recall the standard quantities of stochastic programming
\citep{madansky1960,birge1982,birge2011}.
\begin{definition}[Classical quantities]%
\label{def:sp-levels}
For a distribution $P$ on $\mS$ and a fixed decision $z\in X$, the recourse
problem value ($\RP$), the wait-and-see value ($\WS$), and the expected
evaluation value ($\EEV$) are
\begin{equation}\label{eq:sp-levels}
 \begin{aligned}
  \RP(P)&:=\inf_{x\in X}\E_P[f(x,s)],\\
  \WS(P)&:=\E_P\left[\inf_{x\in X}f(x,s)\right],\\
  \EEV(P,z)&:=\E_P[f(z,s)].
 \end{aligned}
\end{equation}
\end{definition}
$\RP(P)$ is the lowest expected cost of a decision taken before the scenario
is revealed (here-and-now).
$\WS(P)$ is the expected cost if the decision may depend on the realized
scenario and is chosen to minimize the cost for each scenario
(wait-and-see).
$\EEV(P,z)$ is the expected cost under $P$ of a decision $z$, which
does not react to the scenario.
\citet{birge2011} define $\EEV$ only for the mean-value decision $\bar x_P$
of Definition~\ref{def:nominal-margin}, and we allow any $z\in X$.
By Assumption~\ref{ass:standing}, $\RP(P)$, $\WS(P)$, and $\EEV(P,z)$ are
finite for every $P\in\mP$ and for $P^*$, so the differences in
Definition~\ref{def:nominal-margin} are well defined.
\begin{definition}[Perfect information, nominal margin, and stochastic solution]%
\label{def:nominal-margin}
For a distribution $P$ on $\mS$ and $z\in X$, the expected value of perfect
information ($\EVPI$) and the nominal margin of $z$ are
\begin{equation}\label{eq:nominal-margin}
 \EVPI(P):=\RP(P)-\WS(P),\qquad m_P(z):=\EEV(P,z)-\RP(P).
\end{equation}
Suppose that $\mS\subseteq\R^k$ and that the mean $\E_P[s]$ exists and lies in
$\mS$.
Every $\bar x_P\in\argmin_{x\in X}f(x,\E_P[s])$ is a mean-value decision, and
for a fixed choice of $\bar x_P$ the value of the stochastic solution is
$\VSS(P):=m_P(\bar x_P)$.
\end{definition}
$\EVPI(P)$ is the expected cost saved if one sees the scenario before
deciding, and $m_P(z)$ is the extra expected cost of $z$ compared with an
optimal decision under $P$.
Both are nonnegative, since $\WS(P)\le\RP(P)\le\EEV(P,z)$ for every
$z\in X$, and so is $\VSS(P)$.
The mean-value decision solves the deterministic problem in which the
scenario is replaced by its mean, so $\VSS(P)$ is the expected cost saved by
solving the stochastic problem instead of this simpler one.

We now extend these quantities to the case that the true distribution is only
known to lie in an ambiguity set $\mP$.
Distributionally robust counterparts of several of these quantities have been studied
individually, see the related work in Section~\ref{sec:related-work}.
Here we collect them in one common framework, evaluating each in the worst
case over $\mP$.

\begin{definition}[Distributionally robust quantities]
\label{def:dro-levels}
We define the distribution-disclosed wait-and-see value ($\DWS$), the distribution-disclosed stochastic value ($\DDS$), the distributionally robust expected evaluation value ($\DEEV$) of $z\in X$, and the distributionally robust problem value ($\DRP$):
\begin{equation}\label{eq:levels}
 \begin{aligned}
 \DWS&:=\sup_{P\in\mP}\WS(P),\quad
 \DDS:=\sup_{P\in\mP}\RP(P),\\
 \DEEV(z)&:=\sup_{P\in\mP}\EEV(P,z),\quad
 \DRP:=\inf_{x\in X}\DEEV(x).
 \end{aligned}
\end{equation}
\end{definition}
$\DEEV(z)$ is the worst-case expected cost of the fixed decision $z$, and
$\DRP$ is the lowest worst-case expected cost of a decision taken before the
distribution is known.
For every $P\in\mP$, a distributionally robust optimal decision has expected
cost at most $\DRP$ under $P$.
Hence, $\DRP$ is a guarantee if the true distribution lies in $\mP$.
In contrast, $\DDS$ and $\DWS$ are the worst-case expected costs if the decision maker
learns the distribution, or even the scenario, before deciding.
For $\DDS$, the decision may depend on $P$, and the cost is $\RP(P)$.
For $\DWS$, it may also depend on the scenario $s$, and the cost is $\WS(P)$.
In both cases, the cost is evaluated at the worst distribution in $\mP$, see Table~\ref{tab:information-order} for an overview.

\begin{table}[htbp]
\centering
\caption{Order of events and information at the decision $x$. Arrows give the
order of events for the decision $x$, the distribution $P\in\mP$, and the
scenario $s$. Each value takes the worst case over $\mP$.}%
\label{tab:information-order}
{\setlength{\tabcolsep}{8pt}\renewcommand{\arraystretch}{1.3}
\small
\begin{tabular}{lccl}
\toprule
 & Order of events & Information at decision & Value\\
\midrule
$\DRP$ & $x\to P\to s$ & neither $P$ nor $s$ & $\inf_{x}\sup_{P}\E_P[f(x,s)]$\\
$\DDS$ & $P\to x\to s$ & $P$ & $\sup_{P}\inf_{x}\E_P[f(x,s)]$\\
$\DWS$ & $P\to s\to x$ & $P$ and $s$ & $\sup_{P}\E_P[\inf_{x}f(x,s)]$\\
\bottomrule
\end{tabular}}
\end{table}

\begin{definition}[Derived quantities]%
\label{def:disclosure-gaps}
For $z\in X$, define the value of the distributionally robust solution
($\VDRS$), the distributionally robust value of perfect information
($\DVPI$), and the distributionally robust value of distribution
information ($\DVDI$):
\begin{equation}\label{eq:vdrs-dvpi}
 \VDRS(z):=\DEEV(z)-\DRP,\qquad
 \DVPI:=\DRP-\DWS,\qquad
 \DVDI:=\DRP-\DDS.
\end{equation}
\end{definition}
$\VDRS(z)$ is the reduction in worst-case expected cost from replacing $z$ with a
distributionally robust optimal decision, i.e., the distributionally robust counterpart of $m_P(z)$.
It is zero if and only if $z$ is distributionally robust optimal.
We mainly apply it to the nominal decision.
Let $\hat P\in\mP$ be a nominal distribution, the best available estimate of
the true distribution $P^*$.
Wherever minimizers exist, as in Assumption~\ref{ass:standing}, select
\begin{equation}\label{eq:reference-decisions}
 \hat x^*\in\argmin_{x\in X}\E_{\hat P}[f(x,s)],\qquad
 x_{\mathrm R}\in\argmin_{x\in X}\DEEV(x).
\end{equation}
The nominal decision $\hat x^*$ attains $\RP(\hat P)$ and is optimal if
$\hat P$ is taken to be the true distribution.
The distributionally robust decision $x_{\mathrm R}$ attains $\DRP$ and
minimizes the worst-case expected cost over $\mP$.
If several decisions are optimal, one is selected.
For the nominal decision, $\VDRS(\hat x^*)=\DEEV(\hat x^*)-\DEEV(x_{\mathrm R})$
is the counterpart of $\VSS$.
Section~\ref{sec:bounds-computation} uses $\VDRS(\hat x^*)$ to decide whether
the nominal decision suffices or the distributionally robust problem has to
be solved, as in variants~(B) and~(C) of Section~\ref{sec:capacity-example}.
$\DVPI$ is the counterpart of $\EVPI$, compare
\citet[Definition~3]{maggioni2025} and \citet{iskandar2026}.
$\DVPI$ assumes that the scenario itself is known before deciding, as in the
wait-and-see value.
Additional observations can at best identify the distribution, and the
scenario remains unknown when the decision is taken.
From Section~\ref{sec:bounds-computation} on, we therefore focus on
$\DVDI$.

$\DVDI$ is the improvement of the guarantee when the true distribution is
known before the decision.
Since $\DDS=\sup_{P\in\mP}\RP(P)$, it equals
$\inf_{P\in\mP}\bigl(\DRP-\RP(P)\bigr)$, so this improvement is obtained
whichever $P\in\mP$ is true.
By definition, $\DVDI$ is the minimax gap of
$(x,P)\mapsto\E_P[f(x,s)]$.
Special cases of it appear in the literature
(Section~\ref{sec:related-work}), and Section~\ref{sec:ggdd-zero} discusses
conditions under which it vanishes, using minimax theorems
\citep{sion1958,shapiro2002minimax}.

Table~\ref{tab:taxonomy} lists the distributionally robust quantities
in the right column and their classical counterparts in the middle column.
{For $\mP=\{P\}$, the distributionally robust quantities reduce to their classical
counterparts, with $\VDRS(\hat x^*)=0$ and $\VDRS(\bar x_P)=\VSS(P)$.}
Appendix~\ref{app:acronyms} summarizes the central acronyms and quantities.

\begin{table}[htbp]
\centering
\caption{Classical and distributionally robust comparison quantities. Except in the last row, the middle column is the special case $\mP=\{P\}$ of the right column.}%
\label{tab:taxonomy}
{\setlength{\tabcolsep}{6pt}\renewcommand{\arraystretch}{1.15}
\small
\begin{tabular}{@{}>{\raggedright\arraybackslash}p{.46\linewidth}ll@{}}
\toprule
Comparison & Known distribution $P$ & Ambiguity set $\mP$\\
\midrule
Scenario known before deciding & $\WS(P)$ & $\DWS$\\
Distribution known before deciding, scenario unknown & $\RP(P)$ & $\DDS$\\
Common decision, distribution unknown in $\mP$ & $\RP(P)$ & $\DRP$\\
Fixed decision $z$ & $\EEV(P,z)$ & $\DEEV(z)$\\
Value of perfect information & $\EVPI(P)$ & $\DVPI$\\
Loss of a fixed decision $z$ & $m_P(z)$ & $\VDRS(z)$\\
Value of distribution information & $0$ & $\DVDI$\\
Value of the stochastic solution & $\VSS(P)=m_P(\bar x_P)$ & $\VDRS( \hat{x}^\ast)$\\
\bottomrule
\end{tabular}}
\end{table}
\subsection{Ordering and decomposition}%
\label{sec:Importance}

This subsection shows how the quantities of Section~\ref{sec:definitions} relate to each other.
They form a chain of inequalities (Proposition~\ref{thm:dro-chain}), and
the difference between the worst-case expected cost of the nominal decision and its nominal
optimal value splits into three terms that the chain shows to be
nonnegative (Corollary~\ref{prop:vdrs-zero}).
Assumption~\ref{ass:standing} applies throughout.

\begin{proposition}\label{thm:dro-chain}
For every $z\in X$ and every $P\in\mP$, in particular $P=\hat P$,
\begin{equation}\label{eq:dro-chain}
 \DWS\le\DDS\le\DRP\le\DEEV(z),\qquad
 \RP(P)\le\DDS.
\end{equation}
Hence $\VDRS(z)$, $\DVPI$, $\DVDI$, and $\DDS-\DWS$ are nonnegative, and
$\DVPI$ splits into the two nonnegative parts
\begin{equation}\label{eq:decomposition}
 \DVPI=\DVDI+(\DDS-\DWS).
\end{equation}
\end{proposition}

\begin{proof}
The envelope $v(s)=\inf_{x\in X}f(x,s)$ of Assumption~\ref{ass:standing}
satisfies $v\le f(x,\cdot)$ for every $x\in X$.
Therefore, $\WS(P)=\E_P[v(s)]\le\E_P[f(x,s)]$ for every $x\in X$, so
$\WS(P)\le\RP(P)$ for every $P$, and taking the supremum over $P$ yields
$\DWS\le\DDS$.
For every $x\in X$, $\DDS=\sup_P\RP(P)\le\sup_P\E_P[f(x,s)]=\DEEV(x)$, and
taking the infimum over $x$ gives $\DDS\le\DRP$, the minimax inequality
$\sup_P\inf_x\le\inf_x\sup_P$.
$\DRP\le\DEEV(z)$ and $\RP(P)\le\DDS$ hold by definition.
All values in~\eqref{eq:dro-chain} are finite by
Assumption~\ref{ass:standing}, so~\eqref{eq:decomposition} follows from
the definitions of $\DVPI$ and $\DVDI$.
\end{proof}

Read from right to left, the chain in~\eqref{eq:dro-chain} relaxes the
decision step by step: $\DEEV(z)$ evaluates a fixed decision, $\DRP$
optimizes the decision, $\DDS$ lets it depend on the distribution, and
$\DWS$ also on the scenario.
Each relaxation can only lower the worst-case expected cost.

Equation~\eqref{eq:decomposition} splits the value of perfect
information into two parts.
The first part, $\DVDI$, is what knowing the distribution before deciding
gains.
The second part, $\DDS-\DWS$, measures the additional reduction from
observing the scenario before deciding.
Thus, the decomposition shows how much of the value of perfect information
can already be obtained by learning the distribution.
All inequalities in~\eqref{eq:dro-chain} can be strict, and $\DVPI$ can
exceed $\sup_{P\in\mP}\EVPI(P)$, as the following example shows.

\begin{example}[Strict chain]\label{ex:strict}
Let three decisions have the cost vectors
$c_i=(f(x_i,s_0),f(x_i,s_1))$ given by $c_1=(0,2)$, $c_2=(2,1)$, and
$c_3=(3,3)$, and let $\mP$ contain all distributions on $\{s_0,s_1\}$,
with $p=P\{s=s_0\}\in[0,1]$.
For $z=x_3$, $(\DWS,\DDS,\DRP,\DEEV(z))=(1,\tfrac43,2,3)$, so all
inequalities in~\eqref{eq:dro-chain} are strict.
$\DWS$ is attained at $p=0$ and $\DDS$ at $p=1/3$.
Moreover, $\sup_{P\in\mP}\EVPI(P)=2/3$, attained at $p=1/3$, whereas
$\DVPI=1$.
\end{example}

The next corollary applies the chain to the nominal decision $\hat x^*$.
\begin{corollary}\label{prop:vdrs-zero}
For a selected nominal optimizer $\hat x^*$, the difference
$\DEEV(\hat x^*)-\RP(\hat P)$ splits as
\begin{equation}\label{eq:split}
 \DEEV(\hat x^*)-\RP(\hat P)
 =\VDRS(\hat x^*)+\DVDI+\bigl(\DDS-\RP(\hat P)\bigr),
\end{equation}
and all terms are nonnegative.
\end{corollary}

\begin{proof}
Adding and subtracting $\DRP$ and $\DDS$ yields~\eqref{eq:split}, and
Proposition~\ref{thm:dro-chain} proves nonnegativity.
\end{proof}

Only the first term on the right-hand side of Equation~\eqref{eq:split} depends on the decision. Replacing $\hat x^*$ by a
distributionally robust optimal decision $x_{\mathrm R}$ removes this term, since $\VDRS(x_{\mathrm R})=0$.
The term $\DVDI$ is what knowing the distribution before deciding would
gain, and $\DDS-\RP(\hat P)$, the cost of ambiguity, is how much higher the optimal expected cost is
under the least favorable distribution in $\mP$ than under $\hat P$.
No decision can remove these two terms, and both can be positive even when
$\hat x^*$ is already distributionally robust optimal.
A large difference therefore does not by itself show that the distributionally
robust problem is worth solving.
Example~\ref{ex:premium-decomposition} illustrates this with two instances
that have the same difference but split it differently.

\begin{example}%
\label{ex:premium-decomposition}

There are two scenarios $s_1$ and $s_2$, and $\mP$ contains all
distributions on them. Let $X=\{x_1,x_2\}$.

(a) Let $f(x_1,s_1)=f(x_2,s_2)=0$ and $f(x_1,s_2)=f(x_2,s_1)=8$.
Under the nominal distribution $\hat P$ with
$\hat P(s_1)=\hat P(s_2)=\tfrac12$, each decision has expected cost $4$ and is
nominally optimal, so $\RP(\hat P)=4$.
In the worst case, all mass lies on the scenario in which the decision costs
$8$, so $\DEEV(\hat x^*)=\DRP=8$.
Knowing the true distribution before deciding, one would take $x_1$ if the second scenario has
probability at most $1/2$ and $x_2$ otherwise.
The expected cost is then at most $4$, with equality under $\hat P$, so
$\DDS=4$.
The difference $4$ splits into $0+4+0$ and is entirely the value of
distribution information.

(b) Let $f(x_1,s_1)=0$, $f(x_1,s_2)=4$, and $f(x_2,s_1)=f(x_2,s_2)=1$.
Under the nominal distribution $\hat P$ with $\hat P(s_1)=1$, $x_1$ has expected cost $0$ and $x_2$ has $1$, so
$\hat x^*=x_1$ and $\RP(\hat P)=0$.
The worst case for $x_1$ puts all mass on the second scenario, where
$x_1$ costs $4$, so $\DEEV(\hat x^*)=4$.
The decision $x_2$ has expected cost $1$ under every distribution, so
$\DRP=1$.
Under the point mass on $s_2$, $x_2$ is also optimal, so $\DDS=1$.
The difference $4$ splits into $3+0+1$: switching to $x_2$ gains $3$, and the
remaining unit is the increase of the optimal expected cost from $\hat P$ to
the least favorable distribution.

The difference is $4$ in both instances, but switching the decision recovers
nothing in (a) and three units in (b).
\end{example}

\begin{example}[Capacity planning, continued]%
\label{ex:capacity}
The capacity example of Section~\ref{sec:capacity-example} shows the same
effect as Example~\ref{ex:premium-decomposition} in a less extreme form.
Table~\ref{tab:capacity-example} gives the decomposition~\eqref{eq:split}
for its four variants.
The difference is $54.2$ percent in both~(C) and~(D) and does not
distinguish them, but its three terms do.

\begin{table}[htbp]
	\centering
	\caption{Decomposition~\eqref{eq:split} in the capacity example, in percent
		of $\RP(\hat P)$. Capacities $\hat x^*$ and $x_{\mathrm R}$ in units.}%
	\label{tab:capacity-example}
	{\small\setlength{\tabcolsep}{5pt}\renewcommand{\arraystretch}{1.15}
		\begin{tabular}{@{}lrrrrrr@{}}
			\toprule
			Variant & $\hat x^*$ & $x_{\mathrm R}$ & Difference &
			$\VDRS(\hat x^*)$ & $\DVDI$ & $\DDS-\RP(\hat P)$\\
			\midrule
			(A) & 80 & 100 & 22.8 & 5.2 & 0 & 17.7\\
			(B) & 60 & 60 & 24.6 & 0 & 0 & 24.6\\
			(C) & 60 & 42.2 & 54.2 & 9.2 & 0 & 44.9\\
			(D) & 60 & 40 & 54.2 & 7.4 & 1.8 & 44.9\\
			\bottomrule
	\end{tabular}}
\end{table}

Only in~(B) is $\VDRS(\hat x^*)=0$: the nominal capacity is already
distributionally robust optimal, and the whole difference is the third term.
Only in~(D) is $\DVDI>0$: knowing the distribution before deciding would
lower the guarantee by at least $1.8$ percent of $\RP(\hat P)$, whichever
distribution in the band is true (Proposition~\ref{prop:dvdi-guaranteed}).
Variants~(A) and~(C) have the same pattern of terms and differ in whether a
distribution exists that is worst for every decision
(Section~\ref{sec:ggdd-zero}).
\end{example}

All statements of this section concern the specified set $\mP$.
If $P^*\in\mP$, the values of Definition~\ref{def:dro-levels} are upper bounds on the corresponding
values under $P^*$, for example $\E_{P^*}[f(z,s)]\le\DEEV(z)$
(Appendix~\ref{app:data-driven-details}).
For $z=x_{\mathrm R}$, this is the performance guarantee
$\E_{P^*}[f(x_{\mathrm R},s)]\le\DRP$ of data-driven distributionally robust
optimization \citep{esfahani2018}.
A positive $\VDRS(\hat x^*)$ does not imply that $x_{\mathrm R}$ costs less
than $\hat x^*$ under $P^*$.
If $P^*=\hat P$, for example, $\hat x^*$ is optimal under $P^*$, and
$x_{\mathrm R}$ has at least the same expected cost.

\subsection{From quantities to decisions}%
\label{sec:procedure}

Sections~\ref{sec:bounds-computation} and~\ref{sec:ggdd-zero} turn the
quantities of this section into a procedure for a distributionally robust
problem and a tolerance $\delta\ge0$.
Its steps correspond to the variants of the capacity example in
Section~\ref{sec:capacity-example}.
\begin{enumerate}[label=(\arabic*),leftmargin=*,nosep] %
\item If the structure of the problem identifies a distribution in $\mP$
	that is worst for every decision, one stochastic solve under it replaces the
	distributionally robust solve, as in variant~(A)
	(Section~\ref{sec:ggdd-known}).
\item Otherwise, the nominal solve yields a solution $\hat x^*$, and bounds on
	$\VDRS(\hat x^*)$ follow without a distributionally robust solve
	(Section~\ref{sec:bounds-computation}).
	They retain $\hat x^*$ if the upper bound on $\VDRS(\hat x^*)$ is at most $\delta$, as in
	variant~(B), or replace the distributionally robust solve by a candidate
	decision if the bounds on $\DRP$ lie within $\delta$ of each other.
	Both require $\DVDI\le\delta$, which the minimax theorems of
	Section~\ref{sec:ggdd-prior} show in advance, for instance for convex
	problems.
\item Otherwise, the distributionally robust problem is solved, as in
	variant~(C), and the saddle point test of
	Section~\ref{sec:ggdd-posterior} shows whether $\DVDI$ is zero.
	If $\DVDI>0$, as in variant~(D), additional observations improve the
	guarantee by at least $\DVDI$ in the limit, provided that the true
	distribution lies in $\mP$ (Section~\ref{sec:ggdd-positive}).
\end{enumerate}
Section~\ref{sec:study-alt-methods} gives the details of the procedure as
applied in the computational study.
\section{VDRS as a decision criterion}%
\label{sec:bounds-computation}

The nominal decision suffices if switching to a distributionally robust
decision lowers its worst-case expected cost by no more than a tolerance $\delta\ge0$,
that is, if $\VDRS(\hat x^*)\le\delta$.
Computing $\VDRS(\hat x^*)$ requires $\DRP$ and thus the distributionally
robust solve that the procedure of Section~\ref{sec:procedure} tries to
avoid.
For a reference decision $x_0\in X$, usually $\hat x^*$, this section
therefore bounds $\VDRS(x_0)$ by an interval $[L,U]$ without a
distributionally robust solve.
The bounds retain $x_0$ if $U\le\delta$.
They replace $x_0$ by the best candidate
decision if upper and lower bounds on $\DRP$ differ by at most $\delta$,
since this candidate is then optimal up to $\delta$.
They show that $x_0$
should be improved if $L>\delta$, since a distributionally robust
decision then lowers the worst-case expected cost by more than $\delta$.
Retain and replace are possible only if $\DVDI\le\delta$, since the
corresponding bounds are at least $\DVDI$.
Section~\ref{sec:ggdd-zero} studies when this holds.
The bounds are useful only if computing them takes less time than the
distributionally robust solve they are meant to avoid, which Section~\ref{sec:study-alt-time}
examines.
Section~\ref{sec:bounds} builds them from candidate decisions and stochastic
solves, and Section~\ref{sec:rates} from the radius of $\mP$ and Lipschitz
constants of the costs.

\subsection{Bounds from candidates and stochastic solves}%
\label{sec:fast-diagnostics}\label{sec:bounds}

Since $\VDRS(x_0)=\DEEV(x_0)-\DRP$, bounds on $\DRP$ yield bounds on
$\VDRS(x_0)$.
According to Proposition~\ref{thm:dro-chain}, we know that $\RP(P)\le\DRP\le\DEEV(x)$ for every feasible decision $x\in X$ and every distribution $P\in\mP$.
Solving the stochastic problem under $P$ provides the value $\RP(P)$ and a feasible
decision.
Candidate distributions are $\hat P$, whose stochastic solve is the
nominal solve, and worst-case distributions of the candidate
decisions.
Candidate decisions are $x_0$ and the decisions returned by these stochastic
solves, including the incumbent of a solver that stops early.
Related bounds obtained by fixing decisions from scenario subproblems
appear in \citet[Section~3.6]{bayraksan2024}.

\begin{proposition}[Bounds from candidates]%
\label{prop:fast-screen}
Let $\tilde X\subseteq X$ be a finite set of candidate decisions with
$x_0\in\tilde X$, and let $\tilde\mP\subseteq\mP$ be a finite nonempty set
of candidate distributions.
Define
\begin{equation}\label{eq:fast-diagnostic-interval}
 \begin{aligned}
 \DRP^-&=\max_{P\in\tilde\mP}\RP(P), & \DRP^+&=\min_{x\in\tilde X}\DEEV(x),\\
 L&=\DEEV(x_0)-\DRP^+, & U&=\DEEV(x_0)-\DRP^-.
 \end{aligned}
\end{equation}
Then
\begin{enumerate}[label=(\alph*),leftmargin=*,nosep] %
\item $\DRP^-\le\DDS\le\DRP\le\DRP^+$ and $0\le L\le\VDRS(x_0)\le U$.
Every $\tilde x\in\tilde X$ with $\DEEV(\tilde x)=\DRP^+$ satisfies
$\VDRS(\tilde x)\le\DRP^+-\DRP^-$.
\item $U\ge\VDRS(x_0)+\DVDI$ and $\DRP^+-\DRP^-\ge\DVDI$.
\end{enumerate}
\end{proposition}

\begin{proof}
(a) $\RP(P)\le\DDS$ for every $P\in\tilde\mP$ by
Proposition~\ref{thm:dro-chain}, and $\DRP\le\DEEV(x)$ for every
$x\in\tilde X$.
Subtracting these bounds from $\DEEV(x_0)$ bounds $\VDRS(x_0)$, and $L\ge0$
since $x_0\in\tilde X$. Moreover,
$\VDRS(\tilde x)=\DRP^+-\DRP\le\DRP^+-\DRP^-$.
(b) By~(a), $\DRP^-\le\DDS=\DRP-\DVDI$ and $\DRP^+\ge\DRP$.
Inserting these into $U$ and $\DRP^+-\DRP^-$ gives~(b).
\end{proof}

Enlarging $\tilde X$ or $\tilde\mP$ can only tighten the bounds.
The proposition remains valid if each input is replaced by a bound in the
safe direction: lower bounds $\RP^-(P)\le\RP(P)$ in $\DRP^-$, upper bounds $\DEEV^+(x)\ge\DEEV(x)$ in $\DRP^+$ and $U$, and a
lower bound $\DEEV^-(x_0)$ in $L$, with $L$ then replaced by
$\max\{0,L\}$.
Such bounds can be much cheaper than the exact values.
Examples are the lower bound of a stochastic solve that stops early, a
mean-value relaxation of $\RP(P)$ if the costs are convex in the scenario
\citep{madansky1959}, the radius bound
$\DEEV(x)\le\E_{\hat P}[f(x,s)]+V_xr$ of Section~\ref{sec:rates}, and the
expected cost $\E_P[f(x_0,s)]$ under some $P\in\mP$ as $\DEEV^-(x_0)$.
Where the worst-case expected cost can be evaluated exactly, as for the KS band of
the capacity test bed (Appendix~\ref{app:computational-algorithms}), no
such bound is needed.

Part~(b) of Proposition~\ref{prop:fast-screen} limits what the bounds can show.
Since $\DDS$ is the largest stochastic optimal value over $\mP$, no
stochastic solve provides a better lower bound on $\DRP$.
The bounds can therefore retain $x_0$ only if $\VDRS(x_0)+\DVDI\le\delta$,
and replace the distributionally robust solve only if $\DVDI\le\delta$.
To show that $x_0$ should be improved, in contrast, a candidate whose
worst-case expected cost lies more than $\delta$ below that of $x_0$ suffices.
A master problem $\min_{x\in X}\max_{P\in\tilde\mP}\E_P[f(x,s)]$ over all
candidate distributions, as in the methods cited in
Section~\ref{sec:related-work}, provides a lower bound between $\DRP^-$
and $\DRP$ that can exceed $\DDS$. It couples the candidate distributions
in one problem, however, whereas $\DRP^-$ needs only the stochastic problem
under one distribution at a time.
If $\DVDI=0$, the upper and lower bounds on $\DRP$ can coincide.
This happens, for instance, if $\tilde\mP$ contains a distribution $\bar P$
that is worst for every decision, that is,
$\E_{\bar P}[f(x,s)]=\DEEV(x)$ for every $x\in X$, and $\tilde X$ contains
a minimizer of its expected cost.
Then $\RP(\bar P)=\inf_{x\in X}\DEEV(x)=\DRP$, and the minimizer has
worst-case expected cost $\DRP$, so
$\DRP^-=\DRP^+=\DRP$ and $L=U=\VDRS(x_0)$.

\begin{example}[Capacity planning, continued]%
\label{ex:capacity-bounds}
In variant~(A) of Section~\ref{sec:capacity-example}, the distribution that
shifts the mass $r_N$ to the highest demand is worst for every
capacity.
With $\tilde\mP$ containing it and $\tilde X$ containing its stochastic
optimum of 100 units, $\DRP^-=\DRP^+$ and $L=U=\VDRS(\hat x^*)$ for $x_0=\hat x^*=80$, which is
5.2 percent of $\RP(\hat P)$ (Table~\ref{tab:capacity-example}).
At a tolerance $\delta$ of 1 percent of $\RP(\hat P)$, the outcome is
replace: the capacity of 100 units is distributionally robust optimal.
In variant~(D), $\DVDI$ is 1.8 percent of $\RP(\hat P)$, so $U$ exceeds
$\VDRS(x_0)$ by at least this amount for every $x_0$.
At the same tolerance, the bounds cannot retain any capacity, not even the
robust one of 40 units, and cannot replace the distributionally robust
solve.
The example thus shows both sides of part~(b): a distribution that is worst
for every decision lets one stochastic solve replace the distributionally
robust solve, whereas a $\DVDI$ above the tolerance rules this out for all
bounds from stochastic solves under single distributions.
\end{example}

In the procedure of Section~\ref{sec:procedure}, no distributionally robust
solve is needed after retain and replace.
Otherwise, the solve follows, and the candidates and distributions can serve
as its warm start.

\subsection{Bounds from the radius and Lipschitz constants}%
\label{sec:rates}

This subsection bounds $\VDRS(\hat x^*)$
by the radius of $\mP$ around $\hat P$, using Lipschitz constants of the
expected costs with respect to a metric on distributions
\citep[see also][]{bartl2021}.
Unlike the bounds of Section~\ref{sec:bounds}, these bounds need no
candidates and no stochastic solve besides the nominal one.
However, the Lipschitz constants are available in closed form only for some
costs and metrics, for instance for piecewise linear costs.
Since the bounds are upper bounds on $\VDRS(\hat x^*)$, they can only
retain $\hat x^*$.
If they do, no solve beyond the nominal one is needed.

Let $d$ be a metric on a set $\mathcal M$ of distributions on $\mS$ that
contains $\hat P$ and every $P\in\mP$, for instance all distributions with
finite first moment for the type-1 Wasserstein distance.
For a function $g$ on $\mS$ with finite expectation under every
$P\in\mathcal M$, define the
sensitivity and the radius
\begin{equation}\label{eq:sensitivity-definition}
 V_d(g):=\sup_{\substack{P,Q\in\mathcal M\\P\ne Q}}
 \frac{|\E_P[g]-\E_Q[g]|}{d(P,Q)},\qquad
 r:=\sup_{P\in\mP}d(P,\hat P).
\end{equation}
Balls around $\hat P$ with respect to $d$ are standard ambiguity sets
\citep[e.g.,][]{kuhn2025dro}, and for them $r$
is at most the radius of the ball.
By definition, $V_d(g)$ is the smallest Lipschitz constant of
$P\mapsto\E_P[g]$, so the expectation of $g$ under any $P\in\mP$ differs
from that under $\hat P$ by at most
\begin{equation*}
 |\E_P[g]-\E_{\hat P}[g]|\le V_d(g)\,r
 \qquad\text{for all }P\in\mP.
\end{equation*}
Both $V_d(g)$ and $r$ can be infinite, with the convention $0\cdot\infty=0$,
and the bounds below are informative only if they are finite.

The sensitivity does not depend on $\mP$, and for the following metrics it
has a simple upper bound.
For the type-1 Wasserstein distance induced by a metric on $\mS$, $V_d(g)$
is at most the Lipschitz constant of $g$ with respect to this metric, by
Kantorovich--Rubinstein duality
\citep[see][Theorem~3.2]{esfahani2018}.
For the total variation distance $d(P,Q)=\sup_A|P(A)-Q(A)|$, with the
supremum over measurable sets $A\subseteq\mS$, it is at most the
oscillation $\sup g-\inf g$.
For the Kolmogorov--Smirnov (KS) distance on a finite ordered support
$s_1<\cdots<s_n$, it is at most the variation
$\sum_{j<n}|g(s_{j+1})-g(s_j)|$ of $g$ along this order
(Lemma~\ref{lem:ks-sensitivity}).

Write $V_x=V_d(f(x,\cdot))$ for the sensitivity of the cost of $x$.
Applied to $g=f(x,\cdot)$, the bound above reads
$\DEEV(x)\le\EEV(\hat P,x)+V_xr$ for every $x\in X$.
The nominal margin $m_{\hat P}(x)=\EEV(\hat P,x)-\RP(\hat P)$ defined
in~\eqref{eq:nominal-margin} is the amount by which $x$ is more expensive
than $\hat x^*$ under the nominal distribution.
It is nonnegative, and zero for $\hat x^*$ and every other nominal
optimizer.
Part~(b) of the following proposition compares $\hat x^*$ with each $x$ through this margin and the cost difference
$g_x:=f(\hat x^*,\cdot)-f(x,\cdot)$.

\begin{proposition}[Bounds from the radius]\label{thm:rates}
\begin{enumerate}[label=(\alph*),leftmargin=*,nosep] %
\item If $V_{\hat x^*}$ is finite, the worst-case expected cost of the nominal
decision exceeds its nominal cost by at most $V_{\hat x^*}r$,
\[
 \DEEV(\hat x^*)-\RP(\hat P)\le V_{\hat x^*}r .
\]
In particular, $\VDRS(\hat x^*)$, $\DVDI$, and $\DRP-\RP(\hat P)$ are at
most $V_{\hat x^*}r$.
\item If $V_d(g_x)$ is finite for every $x\in X$, then
\[
 \VDRS(\hat x^*)\le\sup_{x\in X}\max\bigl\{0,\;V_d(g_x)\,r-m_{\hat P}(x)\bigr\}.
\]
The same bound holds for $\DVDI$ and for the sum
$\VDRS(\hat x^*)+\DVDI$.
\end{enumerate}
\end{proposition}
The proof is in Appendix~\ref{app:decision-bound-proofs}.
Part~(a) needs only the sensitivity of the nominal decision, and it retains
$\hat x^*$ if $V_{\hat x^*}r\le\delta$.
In part~(b), moving the distribution within $\mP$ changes $\E_P[g_x]$
by at most $V_d(g_x)r$, so the worst-case expected cost of $x$ lies at most
$V_d(g_x)r-m_{\hat P}(x)$ below that of $\hat x^*$.
Since only the cost difference matters, part~(b) can be much tighter
than~(a).
Neither part dominates the other, and the smaller of the two bounds applies.
A zero bound in~(b) implies that $\hat x^*$ is optimal under every $P\in\mP$.
This is more than distributionally robust optimality requires, and the bound
can stay positive for a distributionally robust optimal $\hat x^*$, for instance
if another nominal optimizer $x$ has zero margin and $V_d(g_x)>0$.

The bound in~(b) is zero if and only if $r\le\rho_x$ for every $x\in X$,
where $\rho_x=m_{\hat P}(x)/V_d(g_x)$ is the critical radius of $x$,
with $\rho_x=\infty$ if $V_d(g_x)=0$.
For finite $X$, the supremum is a maximum of $|X|$ terms.
Each term needs the nominal expected cost of $x$ and $V_d(g_x)$, but no
optimization over $\mP$.
If, in addition, the nominal optimizer is unique, all critical radii are
positive, so $\hat x^*$ is distributionally robust optimal once the radius
falls below the smallest of them.
Radii of data-driven ambiguity sets shrink as observations accumulate, so
distributionally robust modeling eventually stops changing such decisions
(Corollary~\ref{cor:collapse}).
For the asymptotic convergence of distributionally robust solutions, see
\citet{esfahani2018,aigner2023overtime}.

For infinite $X$, suppose that there are constants $\Lambda,\kappa>0$ with
$V_d(g_x)\le\Lambda\|x-\hat x^*\|$ and
$m_{\hat P}(x)\ge\kappa\|x-\hat x^*\|$ for every $x\in X$.
Then $\rho_x\ge\kappa/\Lambda$ for every $x$, and the bound is zero for
$r\le\kappa/\Lambda$.
A constant $\kappa$ exists if the nominal expected cost is convex and
piecewise linear on a polyhedral $X$ with a unique minimizer, as in
two-stage linear programs with finitely many scenarios
(Lemma~\ref{lem:linear-growth}).
For total variation, $\Lambda$ can be taken as twice a Lipschitz constant
of $f(\cdot,s)$ that holds for every $s$, but not every metric and cost function
admit such a $\Lambda$.

\begin{example}[Capacity planning, continued]%
\label{ex:capacity-margin}
In variant~(B) of Section~\ref{sec:capacity-example}, the nominal capacity
is 60 units, and the capacity with the smallest critical radius is 120
units, with $\rho_x=0.30$.
The band has the smaller radius $0.245$, so the bound of
Proposition~\ref{thm:rates}(b) is zero and retains $\hat x^*$ right after the
nominal solve.
How often this happens depends on the sample.
Over 400 samples of size 25 from $P^*$ and at a tolerance of 1 percent of
$\RP(\hat P)$, the bound retained $\hat x^*$ in 97.25 percent of the
samples, all but one of the samples in which retain holds.
With steps of 20 units at the same costs, retain holds in 20 percent of the
samples, but the bound retains $\hat x^*$ in only four of the 400 samples.
A neighbor of the nominal capacity is then only slightly more expensive
under $\hat P$, so its critical radius is small.
The bound is thus effective if the available decisions are coarse relative to the
spread of the demand.
\end{example}

All upper bounds of this section also bound $\DVDI$ from above, so they can make
the distributionally robust solve unnecessary only if $\DVDI\le\delta$.
Section~\ref{sec:ggdd-zero} studies when $\DVDI$ vanishes, so that one
stochastic solve can replace the distributionally robust one, and what a
positive $\DVDI$ implies.
\section{DVDI as a decision criterion}%
\label{sec:ggdd-zero}

The $\DVDI=\DRP-\DDS$ states how much the guarantee $\DRP$ improves if the
true distribution is known before the decision (Table~\ref{tab:information-order}).
By Section~\ref{sec:bounds-computation}, $\DVDI\le\delta$ is a necessary
condition for the bounds to make the distributionally robust solve
unnecessary.
The $\DVDI$ vanishes for convex problems that satisfy the conditions of a
minimax theorem (Section~\ref{sec:ggdd-prior}), and on the capacity test
bed of the computational study it is at most 0.02 percent of $\RP(\hat P)$
in 280 of 320 runs
(Section~\ref{sec:study-alt-decisions}).

If $\DVDI=0$ and the supremum defining $\DDS$ is attained, $\DRP$ is the
optimal value of the stochastic problem under some $\bar P\in\mP$
(Proposition~\ref{prop:saddle-test}).
If $\bar P$ can be found before the distributionally robust solve, which
requires special structure, one stochastic solve under $\bar P$ yields $\DRP$
without the distributionally robust solve. Its solution is also
distributionally robust optimal if it is unique or if $\bar P$ is worst for
every decision, as in variant~(A) of the capacity example and
unlike variant~(C) (Section~\ref{sec:ggdd-known}).

If $\DVDI>0$, $\DRP$ is not the optimal value of the stochastic problem
under any $P\in\mP$.
If the true distribution lies in $\mP$, additional observations can
improve the guarantee by at least $\DVDI$ in the limit, as the sample size
grows and the ambiguity set concentrates around the true distribution.

Section~\ref{sec:ggdd-posterior} characterizes a zero $\DVDI$ and gives a
test after a distributionally robust solve.
Section~\ref{sec:ggdd-prior-tests} gives tests before it, which the
procedure of Section~\ref{sec:procedure} applies before the nominal solve.
Section~\ref{sec:ggdd-positive} states what a positive $\DVDI$ implies for
additional observations.
Assumption~\ref{ass:standing} applies throughout.
Some results below additionally assume that the supremum defining $\DDS$ is
attained.

\subsection{Characterizing $\DVDI$ by worst-case distributions}%
\label{sec:ggdd-posterior}\label{sec:ggdd-criteria}

If the supremum defining $\DDS$ is attained, a zero $\DVDI$ means that some
distribution in $\mP$ is so unfavorable that its own stochastic optimum
costs as much as the guarantee $\DRP$.
Knowing the true distribution before deciding then does not improve $\DRP$.
Such a distribution is a worst-case distribution of every distributionally
robust optimizer $x_{\mathrm R}$.
After a distributionally robust solve, one stochastic solve under a
worst-case distribution of $x_{\mathrm R}$ can therefore show that
$\DVDI=0$.
The test does not change $x_{\mathrm R}$, but if it succeeds, additional
observations give no improvement of $\DRP$ that is guaranteed whichever
$P\in\mP$ is true (Section~\ref{sec:ggdd-positive}).

\begin{proposition}[Saddle point test for $\DVDI$]%
\label{prop:saddle-test}
Let $x_{\mathrm R}$ be distributionally robust optimal, let
$\mathcal W=\argmax_{P\in\mP}\E_P[f(x_{\mathrm R},s)]$ be the set of its
worst-case distributions, and let $\bar P\in\mathcal W$.
\begin{enumerate}[label=(\alph*),leftmargin=*,nosep] %
\item $\DVDI\le\DRP-\RP(\bar P)$.
If $\RP(\bar P)=\DRP$, then $\DVDI=0$, every distributionally robust
optimizer minimizes $\E_{\bar P}[f(x,s)]$, and if $\E_{\bar P}[f(x,s)]$
has a unique minimizer, it is the unique distributionally robust optimizer.
\item If the supremum defining $\DDS$ is attained and $\DVDI=0$, then
$\RP(P)=\DRP$ for some $P\in\mathcal W$.
\item Let $\mS\subseteq\R^k$ be a Borel set, let $\mP$ be weakly compact, let
$\bar x\in X$, and let $f(x_{\mathrm R},\cdot)$ and $f(\bar x,\cdot)$ be
upper semicontinuous and bounded above.
If $\E_P[f(\bar x,s)]<\E_P[f(x_{\mathrm R},s)]$ for every $P\in\mathcal W$, then
\[
 \DVDI\ge\DRP-\max_{P\in\mP}\min\{\E_P[f(x_{\mathrm R},s)],\E_P[f(\bar x,s)]\}>0.
\]
\item Let the supremum defining $\DDS$ be attained.
If $\DVDI=0$, every distribution attaining it is a worst-case distribution
of every distributionally robust optimizer.
Hence, if two distributionally robust optimizers have disjoint sets of
worst-case distributions, then $\DVDI>0$.
\end{enumerate}
\end{proposition}
The proof is in Appendix~\ref{app:ggdd-proofs}.

Parts~(a) and~(b) are the saddle point characterization of equal optimal
values \citep{sion1958,shapiro2002minimax}.
Since $\E_{\bar P}[f(x_{\mathrm R},s)]=\DRP$, the condition
$\RP(\bar P)=\DRP$ holds exactly if $x_{\mathrm R}$ also minimizes
$\E_{\bar P}[f(x,s)]$, that is, if the distributionally robust decision solves the stochastic
problem under its own worst-case distribution.
If $\DVDI=0$, part~(b) guarantees this for some $P\in\mathcal W$, but not
necessarily for the chosen $\bar P$ if $\mathcal W$ has several elements.
Part~(c) is a one-sided version of Danskin's theorem
\citep{danskin1966}, and provides a sufficient condition for a positive $\DVDI$.

After a distributionally robust solve, a test based on
Proposition~\ref{prop:saddle-test} decides in three steps whether $\DVDI$
is zero or positive.
First, a distributionally robust solve gives $x_{\mathrm R}$, $\DRP$, and a
worst-case distribution $\bar P\in\mathcal W$.
Second, a stochastic solve under $\bar P$ yields $x_{\bar P}$ and $\RP(\bar P)$.
If $\RP(\bar P)=\DRP$, then $\DVDI=0$.
Otherwise, $\DRP-\RP(\bar P)$ bounds $\DVDI$ from above, and if $\bar P$ is
the only worst-case distribution of $x_{\mathrm R}$, part~(c) shows
$\DVDI>0$ under its conditions.
Third, the bound of part~(c) is the first step of a restricted master
problem that computes $\DDS$.
For finite $X$ and $\mS$ and a polyhedral $\mP$, $\DDS$ is also the value
of one linear program (Appendix~\ref{app:finite-disclosure}).
For a finite set $J$ of decisions,
$\max_{P\in\mP}\min_{x\in J}\E_P[f(x,s)]$ bounds $\DDS$ from above, and a
stochastic solve at its maximizer adds a decision to $J$ and a lower bound
on $\DDS$.
Started from $J=\{x_{\mathrm R},x_{\bar P}\}$ and continued, the method
reaches $\DDS$ after finitely many steps if $X$ is finite and the restricted
master problems attain their maxima, and so decides
the positivity of $\DVDI$ also if
$x_{\mathrm R}$ has several worst-case distributions.
Such ties arise, for instance, from equal costs of $x_{\mathrm R}$ in two
scenarios under a total variation ball.

Parts~(a) to~(c) hold for every distributionally robust optimizer, so one
suffices.
If several are known, part~(d) can show $\DVDI>0$ without a stochastic
solve.

\subsection{Tests before a distributionally robust solve}%
\label{sec:ggdd-prior-tests}

Unlike the test of Section~\ref{sec:ggdd-posterior}, the tests of this
subsection come before a distributionally robust solve, and if they show
that $\DVDI=0$, they can make it unnecessary.
Both build on the characterization of
Proposition~\ref{prop:saddle-test}.
Section~\ref{sec:ggdd-known} tests a candidate distribution with one
stochastic solve and one worst-case evaluation.
A distribution that is worst for every decision satisfies the condition
$\RP(\bar P)=\DRP$ of Proposition~\ref{prop:saddle-test}(a), and the test
then also gives a distributionally robust optimal decision.
Section~\ref{sec:ggdd-prior} shows $\DVDI=0$ from minimax theorems without
identifying a distribution $\bar P$ with $\RP(\bar P)=\DRP$, so that the bounds of Section~\ref{sec:bounds}
can close.

\subsubsection{Candidate distributions}%
\label{sec:ggdd-known}

For a candidate $\bar P\in\mP$, one computes a stochastic optimum
$x_{\bar P}\in\argmin_x\E_{\bar P}[f(x,s)]$ and evaluates its worst-case
expected cost.
By Proposition~\ref{prop:fast-screen} with $\tilde X=\{x_{\bar P}\}$ and
$\tilde\mP=\{\bar P\}$,
\begin{equation}\label{eq:law-solve}
 \RP(\bar P)\le\DRP\le\DEEV(x_{\bar P}),\qquad
 \VDRS(x_{\bar P})\le\DEEV(x_{\bar P})-\RP(\bar P).
\end{equation}
If $\RP(\bar P)=\DEEV(x_{\bar P})$, then $x_{\bar P}$ is distributionally
robust optimal and $\DVDI=0$, without a distributionally robust solve.
Otherwise, the two values bracket $\DRP$ and bound $\VDRS(x_{\bar P})$, and
the worst-case evaluation is the first step of the restricted master problem
of Section~\ref{sec:ggdd-posterior} with $J=\{x_{\bar P}\}$.
Candidates are, for instance, a worst-case distribution of a cheap decision
such as the nominal one, or the distributions below.
The test succeeds, that is, $\RP(\bar P)=\DEEV(x_{\bar P})$, whenever
$\bar P$ is a worst-case distribution of every decision
\citep{shapiro2002minimax}.

\begin{proposition}[Common worst-case distribution]%
\label{thm:common-worst-distribution}
If $\bar P\in\mP$ satisfies $\E_{\bar P}[f(x,s)]=\DEEV(x)$ for every
$x\in X$, then $\DRP=\DDS=\RP(\bar P)$, $\DVDI=0$, and every minimizer of
$\E_{\bar P}[f(x,s)]$ is distributionally robust optimal.
\end{proposition}

\begin{proof}
By assumption, $\E_{\bar P}[f(x,s)]$ and $\DEEV(x)$ agree on $X$, so they
have the same infimum and the same minimizers, and $\RP(\bar P)=\DRP$.
Since $\RP(\bar P)\le\DDS\le\DRP$, also $\DDS=\DRP$ and $\DVDI=0$.
\end{proof}

We present three cases in which such a distribution can be identified:
concave costs and convex costs under a known mean, and ordered costs.
The list is not exhaustive.
The first two cases are classical results of the minimax approach to
stochastic programming \citep{dupacova2001minimax}.
Let $\mP$ contain all distributions on a convex support $\mS$ with a given
mean $\mu$.
If each $f(x,\cdot)$ is concave, the point mass at $\mu$ is worst for every
decision, by Jensen's inequality.
If $\mS$ is a simplex, for instance an interval, and each $f(x,\cdot)$ is
convex, the distribution on the vertices of $\mS$ with mean $\mu$ is worst
for every decision \citep{madansky1959}.
In both cases, the worst-case distribution does not depend on the feasible
set $X$, which may also be integer
\citep[Propositions~6.1 and~6.2]{kuhn2025dro}.
For a linear recourse problem, the recourse cost is concave in uncertain
costs, as a minimum of linear functions, and convex in uncertain
right-hand sides, by linear programming duality.

In the third case, the scenarios are ordered, for instance by the size of
a demand, and the cost of every decision is nondecreasing in the scenario.
A distribution in $\mP$ that puts as much probability above every threshold
as $\mP$ allows is then worst for every decision.
If the costs are close to nondecreasing functions, it is worst up to an
error that part~(b) of the following proposition quantifies.

\begin{proposition}[Ordered costs]%
\label{prop:ordered-costs}
Let $\preceq$ be a partial order on $\mS$, and call
$\mathcal T\subseteq\mS$ an upper set if $s\in\mathcal T$ and
$s\preceq s'$ imply $s'\in\mathcal T$.
Let $\bar P\in\mP$ satisfy $\bar P(\mathcal T)\ge P(\mathcal T)$ for every
$P\in\mP$ and every measurable upper set $\mathcal T$.
\begin{enumerate}[label=(\alph*),leftmargin=*,nosep] %
\item If $f(x,\cdot)$ is nondecreasing with respect to $\preceq$ for every
$x\in X$, then $\bar P$
satisfies the assumption of Proposition~\ref{thm:common-worst-distribution}.
\item For a function $c$ on $\mS$ that is integrable under every
$P\in\mP$, let $\zeta(c)$ be its distance in the supremum norm to the
measurable nondecreasing functions.
Then
$\E_{\bar P}[c(s)]\le\sup_{P\in\mP}\E_P[c(s)]\le\E_{\bar P}[c(s)]+2\zeta(c)$.
For $x_{\bar P}\in\argmin_x\E_{\bar P}[f(x,s)]$ and
$c_{\bar P}=f(x_{\bar P},\cdot)$,
\begin{equation}\label{eq:nearly-monotone-optimum}
 \DVDI\le\DRP-\RP(\bar P)\le2\zeta(c_{\bar P}),
 \qquad \VDRS(x_{\bar P})\le2\zeta(c_{\bar P}).
\end{equation}
\end{enumerate}
\end{proposition}
The proof is in Appendix~\ref{app:ggdd-proofs}.

The condition on $\bar P$ states that $\bar P$ dominates every $P\in\mP$ in
the usual stochastic order \citep[Chapter~6]{shaked2007}.
In particular, on $\mS\subseteq\R$, the upper sets are half-lines, so the condition reads
$F_{\bar P}\le F_P$, where $F_P$ is the distribution function of $P$, and
$\zeta(c)=\tfrac12\sup_{s<s'}(c(s)-c(s'))^+$ is half the largest decrease
of $c$.
By part~(b), this decrease bounds the width of the
bracket~\eqref{eq:law-solve} already after the stochastic solve.
The same holds for nonincreasing costs with the order reversed.
Part~(b) needs only the cost of $x_{\bar P}$ to be close to a nondecreasing
function.

\begin{example}[Dominating distributions]%
\label{ex:dominating}
The following sets contain a distribution $\bar P$ as in
Proposition~\ref{prop:ordered-costs}.
In~(a) and~(b), $\mS\subseteq\R$, and $\hat F$ is the distribution
function of $\hat P$.
\begin{enumerate}[label=(\alph*),leftmargin=*,nosep] %
\item The KS band $\{P:\sup_t|F_P(t)-\hat F(t)|\le r\}$ and the
total-variation ball $\{P:\sup_A|P(A)-\hat P(A)|\le r\}$, if
$\mS$ has a largest element $s_{\max}$.
The distribution $\bar P$ moves the mass $r$ from the lowest
scenarios of $\hat P$ to $s_{\max}$, and its distribution function is
\begin{equation}\label{eq:ordered-worst-distribution}
 \bar F(t)=\max\{\hat F(t)-r,0\}\quad\text{for }t<s_{\max}.
\end{equation}
\item The CVaR set $\{P:P\le\hat P/\alpha\}$ with
$0<\alpha\le1$.
The distribution $\bar P$ is $\hat P$ conditioned on its upper
$\alpha$-tail, and its distribution function is
\begin{equation}\label{eq:ordered-worst-distribution-cvar}
 \bar F(t)=\max\{(\hat F(t)-1+\alpha)/\alpha,0\}.
\end{equation}
\item The type-$\infty$ Wasserstein ball with respect to the maximum norm,
that is, the set of distributions $P$ on $\mS=\R^k$ or on a closed box
$\mS\subset\R^k$, with the componentwise order, for which a coupling of
$P$ and $\hat P$ satisfies $\|s-\hat s\|_\infty\le r$ almost surely.
The distribution $\bar P$ shifts every scenario of $\hat P$ by
$r$ in each component, clipped at the upper corner if $\mS$ is a
box.
\end{enumerate}
For ordered costs and these sets, one stochastic solve under $\bar P$ thus
replaces the distributionally robust solve.
\end{example}

Costs are ordered, for instance, if a larger scenario tightens the
constraints of the recourse problem.
If the recourse cost is
$\omega(x,s)=\min\{q^\top y:Ax+Wy\ge b(s),\ y\in\mathcal Y\}$ with $b$
nondecreasing in the scenario, a larger requirement shrinks the feasible
recourse set, so $\omega(x,\cdot)$ is nondecreasing for every first-stage
decision, including integer ones.
Examples are demands that capacity, recourse purchases, or backorders must
cover, as long as surplus capacity carries no cost.
In variant~(A) of the capacity example, all cost vectors are nondecreasing,
and the dominating distribution of Example~\ref{ex:dominating}(a) is
$\bar P=(0,0,0.026,0.350,0.300,0.324)$.
The stochastic problem under $\bar P$ has the value $\DRP$ and returns the
robust capacity of 100 units.
In variants~(C) and~(D), unused capacity makes each cost vector decrease up
to the capacity and increase beyond it.
The stochastic problem under the same $\bar P$ returns 80 units, whose
worst-case expected cost exceeds $\DRP$ by 32 and 30 percent of $\RP(\hat P)$,
respectively.

However, dominating distributions are rare beyond scalar scenarios.
In Example~\ref{ex:dominating}, the sets in~(a) and~(b) require a scalar
scenario or scenarios driven by one factor.
With several components, only~(c) remains, with costs nondecreasing in
every component.
Scenarios of optimization problems are often high-dimensional, with
demands, prices, or yields that move in different directions, and then the
costs are not monotone in a common order.
Wasserstein balls of finite order and divergence sets need not contain a
dominating distribution either, and a set with a fixed mean contains one
only if it is a singleton.

\subsubsection{Minimax theorems}%
\label{sec:ggdd-prior}\label{sec:ggdd-convex}

By definition, $\DVDI$ is the minimax gap of $(x,P)\mapsto\E_P[f(x,s)]$
(Section~\ref{sec:taxonomy}).
Since this function is linear in $P$, minimax theorems show that the gap is
zero if the decisions and the ambiguity set are convex, the expected costs
are quasiconvex and lower semicontinuous in the decision, and the decisions
or the distributions range over a compact set.

\begin{proposition}[Convex problems]\label{thm:ggdd-convex}
Let $X\subseteq\R^d$ and $\mP$ be convex, and let $x\mapsto\E_P[f(x,s)]$ be
quasiconvex and lower semicontinuous on $X$ for every $P\in\mP$.
Then $\DVDI=0$ in each of the following cases.
\begin{enumerate}[label=(\alph*),leftmargin=*,nosep] %
\item $X$ is compact.
\item $\mS\subseteq\R^k$ is a Borel set, $\mP$ is weakly compact, and each
$f(x,\cdot)$ is upper semicontinuous and bounded above.
\end{enumerate}
In case~(a), the infimum defining $\DRP$ is attained.
In case~(b), the supremum defining $\DDS$ is attained.
\end{proposition}

Both cases follow from Sion's theorem \citep{sion1958}, and the proof is in
Appendix~\ref{app:ggdd-proofs}.
The quasiconvexity holds, for instance, if each $f(\cdot,s)$ is convex.
Quasiconvexity of each $f(\cdot,s)$ does not suffice, since a sum of
quasiconvex functions need not be quasiconvex.
The semicontinuity in $x$ holds, for instance, if each $f(\cdot,s)$ is lower
semicontinuous and $f$ is bounded below.
Case~(b) applies, for instance, to every convex, weakly closed ambiguity set
on a compact support, in particular on a finite one, if each $f(x,\cdot)$ is
upper semicontinuous \citep[Proposition~3.6]{kuhn2025dro}.
On a closed support, it also applies to $p$-Wasserstein balls around a distribution with finite
$p$-th moment and to divergence balls whose entropy function grows
superlinearly if each
$f(x,\cdot)$ is upper semicontinuous and bounded above
\citep[Proposition~3.12, Theorem~3.19]{kuhn2025dro}.

If the expected costs are lower semicontinuous in $x$, a positive $\DVDI$
thus needs nonconvex
decisions, such as integer choices or a finite candidate list, expected
costs that are not quasiconvex, such as those from fixed charges or integer
recourse, a nonconvex ambiguity set, or a setting in which neither~(a)
nor~(b) applies.
Variant~(C) of the capacity example is convex and has $\DVDI=0$ by
case~(a), and variant~(D), which only
restricts the capacity to multiples of 20, has $\DVDI=0.95$, about 1.8 percent of
$\RP(\hat P)$.

Proposition~\ref{thm:ggdd-convex} shows $\DVDI=0$ without identifying a
distribution $\bar P$ with $\RP(\bar P)=\DRP$.
Such a $\bar P$ maximizes $\RP$ over $\mP$, and a method that maximizes
$\RP$, such as the restricted master problem of
Section~\ref{sec:ggdd-posterior}, also gives $\DRP$.
If the proposition applies, the test of Section~\ref{sec:ggdd-posterior}
is not needed.

\subsection{Interpreting a positive $\DVDI$}%
\label{sec:ggdd-positive}

A positive $\DVDI$ is the last case of the procedure of
Section~\ref{sec:procedure}, after the distributionally robust solve.
It means that no single distribution in $\mP$ attains the guarantee $\DRP$.
Learning the distribution before deciding then improves the guarantee by at
least $\DVDI$, whichever distribution in $\mP$ is true, and additional
observations can achieve this in the limit.
Let $\hat P_N$ be the empirical distribution of $N\ge1$ independent
observations from $P^*$, and let $\mP_N$ be an ambiguity set that contains
$\hat P_N$.
A subscript $N$ denotes evaluation over $\mP_N$.

\begin{proposition}[Value of learning the distribution]%
\label{prop:dvdi-guaranteed}
\begin{enumerate}[label=(\alph*),leftmargin=*,nosep] %
\item For every $P\in\mP$, $\DRP-\RP(P)\ge\DVDI$, with equality at every
maximizer of $\RP$ over $\mP$.
\item Let every $f(x,\cdot)$ be integrable under $P^*$ with finite
sensitivity $V_x$ (Section~\ref{sec:rates}), and let the radius $r_N$ of
$\mP_N$ tend to zero almost surely.
Then, for the current sample size $N$ and larger sample sizes $N'\ge N$,
\[
 \limsup_{N'\to\infty}\DRP_{N'}\le\RP(P^*)\quad\text{almost surely},
\]
and $\RP(P^*)\le\DRP_N-\DVDI_N$ if $P^*\in\mP_N$.
\end{enumerate}
\end{proposition}

\begin{proof}
(a) By definition, $\RP(P)\le\DDS=\DRP-\DVDI$, with equality if $P$
maximizes $\RP$ over $\mP$.
(b) Let $x_k\in X$ satisfy $\E_{P^*}[f(x_k,s)]\to\RP(P^*)$.
For every $k$, $\DRP_{N'}\le\DEEV_{N'}(x_k)$, and
$\DEEV_{N'}(x_k)\to\E_{P^*}[f(x_k,s)]$ almost surely by
Proposition~\ref{prop:empirical-benchmarks} in
Appendix~\ref{app:data-driven-details}.
On the intersection of these countably many events of probability one,
$\limsup_{N'}\DRP_{N'}\le\E_{P^*}[f(x_k,s)]$ for every $k$, and $k\to\infty$
gives the first inequality.
Part~(a) for $\mP_N$ and $P=P^*$ gives the second.
\end{proof}

The assumptions of part~(b) hold, for instance, for KS bands with the
radius $r_N$ of Section~\ref{sec:capacity-example} on a finite support, as
in variant~(D) of the capacity example.
The proposition has three limitations.
First, the proposition concerns the guarantee $\DRP$, not the decision.
The distributionally robust decision can still be optimal under the true
distribution (Example~\ref{ex:three-rows} below).
Second, part~(b) holds only in the limit.
A finite number of additional observations need not lower the guarantee,
and a smaller ambiguity set can even have a larger $\DVDI$ (Example~\ref{ex:three-rows} below and Remark~\ref{rem:finite-batches}).
Third, the second inequality of part~(b) requires $P^*\in\mP_N$, which
data-driven sets ensure only with a prescribed confidence level
(Appendix~\ref{app:data-driven-details}).

\begin{example}[Positive $\DVDI$ and optimal decisions]%
\label{ex:three-rows}
Let $\mP$ contain all distributions on two scenarios $s_1,s_2$, let
$p=P(s_2)$, and let $X=\{x_1,x_2,x_3\}$ with $f(x_1,s_1)=f(x_2,s_2)=0$,
$f(x_1,s_2)=f(x_2,s_1)=2$, and $f(x_3,s_1)=f(x_3,s_2)=3/2$.
The worst-case expected costs of $x_1$, $x_2$, and $x_3$ are $2$, $2$, and
$3/2$, so $\DRP=3/2$.
The expected costs of $x_1$ and $x_2$ are $2p$ and $2(1-p)$, whose minimum is at
most one, with equality at $p=1/2$.
Thus, $\DDS=1$ and $\DVDI=1/2$.
The distributionally robust decision $x_3$ has expected cost $3/2$ under
every distribution, at least $\DVDI$ more than the stochastic optimum.
If $X=\{x_1,x_2\}$, then $\DRP=2$ and $\DVDI=1$, but the distributionally
robust decision $x_1$ is optimal under the point mass on $s_1$.
A positive $\DVDI$ thus does not determine whether the distributionally
robust decision is suboptimal under the true distribution.
Finally, let $X=\{x_1,x_2,x_3\}$ again, add a third scenario $s_3$ with
$f(x_i,s_3)=10$ for $i=1,2,3$, and let $\mP$ contain all distributions on
$s_1,s_2,s_3$.
Then $\DRP=\DDS=10$ and $\DVDI=0$.
Restricting $\mP$ to the distributions on $s_1$ and $s_2$ thus raises
$\DVDI$ from $0$ to $1/2$.
\end{example}

\begin{remark}[Finite batches of observations]%
\label{rem:finite-batches}
Part~(b) of Proposition~\ref{prop:dvdi-guaranteed} concerns the limit of
many observations.
Whether a batch of further observations is worth the cost of collecting it
depends on the distribution of these observations, and the ambiguity set
$\mP_N$ contains many distributions but assigns no probabilities to them.
Appendix~\ref{app:finite-batches} therefore places a Dirichlet prior on the
unknown distribution on a finite support and computes the expected saving of
a batch under the resulting predictive distribution.
This assumes that the distributionally robust decision is
required, since a decision maker who uses the predictive distribution to
value data could also use it to choose the decision at once, without
collecting data.
\citet{bertsimas2018robustsaa} value data by the guarantee instead and
estimate its expected reduction from one further observation by resampling
the observed data.
\end{remark}
\section{Computational study}%
\label{sec:study-alt}
We apply the tests of Sections~\ref{sec:bounds-computation}
and~\ref{sec:ggdd-zero} to synthetic instances that extend the capacity
example of Section~\ref{sec:capacity-example} and to instances from two
published studies, on unit commitment \citep{azema2027unit} and on facility
location \citep{liu2022robust}. For both studies, we use the authors' models,
data, and code, including their solvers for the distributionally robust
problems.
We investigate the following questions.
How much of the difference between the worst-case expected cost of the
nominal decision and its nominal cost can a distributionally robust
decision remove?
Which course of action do the tests select, and how often do they avoid
the distributionally robust solve?
When are the tests faster than that full DRO solve?
Sections~\ref{sec:study-alt-decomposition} to~\ref{sec:study-alt-time}
answer these questions in turn across the three studies.

\subsection{Instances}%
\label{sec:study-alt-instances}

\paragraph{Capacity test bed}
The test bed extends the capacity example from one capacity and one demand
to $m$ sites that serve $K$ customers. The firm chooses capacities
$x\in X\subseteq\R^m_+$, and then the demands $s\in\R^K_+$ are revealed. Shipping a unit from site~$i$ to
customer~$k$ costs $t_{ik}$, a unit of unmet demand costs $\pi$, and a unit
of unused capacity costs $h$, as in variant~(C). The total cost is
\[
 f(x,s)=\sum_{i=1}^m c_i(x_i)+
 \min_{\substack{w,e\ge0\\ \sum_i w_{ik}+e_k=s_k\\ \sum_k w_{ik}\le x_i}}
 \Bigl(\sum_{i,k}t_{ik}w_{ik}+\pi\sum_k e_k
 +h\sum_i\bigl(x_i-\textstyle\sum_k w_{ik}\bigr)\Bigr).
\]
With $h=0$, high demand is the worst case for every capacity. With $h>0$,
low demand can be worse for large capacities, so the worst case depends on
the capacity.
Capacities lie in $[0,100]$ and are continuous or modular in multiples
of 25, as in the capacity example. The capacity cost is linear,
$c_i(x_i)=a_i x_i$, or piecewise linear with slopes $a_i$, $3a_i$, and $a_i$
on successive thirds of the capacity range, hence neither convex nor
concave. The four combinations form four classes of ten networks, which
also differ in size (14 to 46 sites), demand distribution, and penalty $\pi$.
The demand vector takes one of 250 values, in which a common market level
scales all customer demands, each with its own factor. The data are the
first $N\in\{20,50,100,250\}$ observations of one stream per network, with
a median of 19 and 134 distinct values for $N=20$ and $N=250$.
The nominal decision minimizes the sample average cost. The ambiguity set
is a Kolmogorov--Smirnov band with the radius $r_N$ of
Section~\ref{sec:capacity-example} for $\beta=0.1$ around the empirical
distribution on all 250 values, observed or not, ordered by total demand.
With $h=0$ and $h=\bar a/2$, where $\bar a$ is the mean unit capacity cost,
the test bed has 320 instances.

\paragraph{Unit commitment}
\citet{azema2027unit} compare ambiguity sets for two-stage unit commitment
on the IEEE 118-bus system with 54 thermal generating units over
24 hours.
The first stage fixes the commitment of all units and the output of 35
of them, and the second stage dispatches the others under net load forecast
errors, with penalties for load shedding and curtailment.
The nominal distribution is the empirical distribution of $S\in\{10,50,100\}$
error scenarios, drawn in three batches from the authors' generator, and
the nominal decision minimizes the sample average cost.
The ambiguity sets are Kullback--Leibler (KL) balls with the authors' three
radius parameters and CVaR sets with $\alpha=0.3$, $0.2$, and $0.1$ in
Example~\ref{ex:dominating}(b).
With error scales 1, 2, and 3, each set has $3\cdot3\cdot3\cdot3=81$
instances, 162 in all.
The authors also provide a 6-bus system with three units. We run it with
the same ambiguity sets, sample sizes, and error scales, but use it only
for Section~\ref{sec:study-alt-decomposition} and the bounds on $\DVDI$.
These bounds need many additional solves, which take only seconds on this
system, and since its DRO solves are just as fast, the tests cannot save
time there.

\paragraph{Facility location}
\citet{liu2022robust} study capacitated facility location. The first stage
opens sites, and the second stage ships to customers and penalizes unmet
demand. The ambiguity set is a moment set. It fixes the support, bounds
the mean, and bounds the
expected Mahalanobis distance from the mean, for one state or separately for
each of several states, such as seasons.
We use their 24 test instances with 10 or 20 candidate sites, 10, 20, 30,
or 50 customers, and one, three, or five states. Their nominal
distribution is the point mass at the mean, which lies in the set, so the
nominal decision is the mean-value design.
The two instances of their case study, with 10 sites, 20 customers, and one
or four states, use the empirical distribution of 36 demand samples.

\subsection{Methods}%
\label{sec:study-alt-methods}

\paragraph{Tests}
For every instance, we apply the procedure of Section~\ref{sec:procedure}
to decide whether a distributionally robust solve can be avoided, up to a
tolerance $\delta$ of 1 or 0.1 percent of $|\RP(\hat P)|$.
Since the solver provides $\RP(\hat P)$ only up to its optimality gap,
we compute $\delta$ from the objective value of the nominal decision, both
for the tests and for the DRO solve.
\begin{enumerate}[label=(\arabic*),leftmargin=*,nosep] %
\item The stochastic problem under $\hat P$ yields the nominal decision $x_0:=\hat x^*$
 and $\RP(\hat P)$.
\item For the fixed decision $x_0$, we compute $\DEEV(x_0)$ and a worst-case
 distribution $P_1$. Both have a closed form for the KS band and the CVaR
 set, whose supports are finite, and follow from a one-dimensional search for the
 KL ball. For the moment set of \citet{liu2022robust}, we
 fix the decision in the authors' constraint generation code, which yields a
 discrete worst-case distribution on demand vectors found by a
 mixed-integer separation problem.
\item Iteratively, in rounds $k=1,2,3$, we bound $\DRP$ from both sides as
 in Sections~\ref{sec:bounds} and~\ref{sec:ggdd-posterior}. The number of
 rounds is fixed in advance as a heuristic trade-off between the effort
 per round and the tightening of the bounds. Round~$k$ has four steps:
 \begin{enumerate}[label=(\alph*),leftmargin=*,nosep] %
 \sloppy
 \item Solve the stochastic problem under $P_k$. Its solution is a
  candidate $x_k$, and its optimal value $\RP(P_k)$ is a lower bound on
  $\DRP$.
 \item Evaluate $x_k$ as in step~(2). Its worst-case expected cost is an
  upper bound on $\DRP$.
 \item Choose $P_{k+1}$. For the polyhedral KS band and CVaR sets,
  $P_{k+1}\in\argmax_{P\in\mP}\min_{0\le j\le k}\E_P[f(x_j,s)]$ maximizes
  the expected cost of the best candidate so far. This restricted master problem is a
  linear program for these sets. For the
  nonpolyhedral KL ball and moment set, we choose $P_{k+1}$ as the worst-case distribution of $x_k$ from~(b).
 \item Using the largest lower bound $\DRP^-$ of~(a) and the smallest upper
  bound $\DRP^+$ of step~(2) and~(b) so far,
  Proposition~\ref{prop:fast-screen} yields the bounds
  $L\le\VDRS(x_0)\le U$. If $U\le\delta$, $x_0$ is within $\delta$ of
  the robust optimum. Retain it and stop.
  If $U>\delta$ but the gap $\DRP^+-\DRP^-$ is at most $\delta$, the best
  candidate is within $\delta$ of the robust optimum. Replace $x_0$ by it
  and stop. If neither holds, continue with the next round.
 \end{enumerate}
 \item If no round ends with retain or replace, we solve the
 distributionally robust problem. The outcome is improve if $L>\delta$,
 which means that the robust decision lowers the worst-case expected cost
 of $x_0$ by more than $\delta$, and open otherwise.
\end{enumerate}
For two of our test problems, the problem structure allows us to shorten or strengthen
the procedure.
On the capacity test bed with $h=0$, the cost of every capacity grows with the
demand of every customer. The KS band then contains the distribution
$\bar P$ of Example~\ref{ex:dominating}(a), which moves the mass $r_N$
from the lowest observed values to the largest support value and is
nearly worst for every capacity. The tests therefore run round~1 first,
with $P_1=\bar P$ in place of the worst-case distribution of $x_0$.
If the worst-case expected cost of the solution $x_1$ exceeds
$\RP(\bar P)\le\DRP$ by at most $\delta$, the outcome is replace and all
other steps are skipped. The nominal solve is then not counted in the time of the tests,
since $\delta$ is an input and we express it relative to $\RP(\hat P)$
only to compare instances. Otherwise, steps~(1) and~(2) and rounds~2 and~3
follow. The check can fail since customer demands deviate from the
market level, so that $\bar P$ need not be a worst-case distribution.

For the CVaR sets in unit commitment, a fourth round replaces step~(3a)
by the robust problem with the commitment fixed to that of $x_0$, which
yields the candidate $x_4$ but no new lower bound on $\DRP$. Without binary variables, this problem is
cheaper to solve than the DRO problem, and unlike the candidates of
stochastic problems, its solution hedges against the worst case.

The bounds from the radius of Proposition~\ref{thm:rates} are not used in this study.
Part~(a) is never tighter than $U$ once step~(2) has computed
$\DEEV(x_0)$, and part~(b) requires a supremum over all decisions, which is computationally expensive.

\paragraph{DRO solve}
For comparison, we also solve every DRO problem directly: as a single
linear or mixed-integer program by Gurobi \citep{gurobi2026} on the test bed, and with the
methods of the original articles in the other two studies, the Benders
decomposition of \citet{azema2027unit} in unit commitment and the
subgradient-based nested Benders decomposition of
\citet{liu2022robust} in facility location.
In the KL master problem of \citet{azema2027unit}, we remove the
nonnegativity bound on an auxiliary variable, since it can overstate the
worst-case expected cost.
The DRO solve yields $\DRP$, a DRO decision, and the time at which its
incumbent and bound first lie within $\delta$. We use them to compute
$\VDRS(x_0)$ in Section~\ref{sec:study-alt-decomposition} and to compare
running times.

\paragraph{Computational setup}
All runs use one core and one solver thread on nodes with two Intel Xeon
Gold 6326 processors (2.9 GHz, 16 cores each) and 256 GB of memory.
Unit commitment uses the authors' Julia environment with Julia 1.11.5 and
Gurobi 12.0.2, and facility location and the test bed use Python with
Gurobi 13.0.3.
The tests and the DRO solve of an instance always run with the same
software on the same node.
Each test run and each DRO solve has a limit of 3600 seconds.
We compare the time of the nominal solve and the tests, plus any DRO solve
still needed, with the time until the DRO solve first reaches the
tolerance~$\delta$. Times are wall-clock times including the model build.
In unit commitment, the authors' code adds the Benders cuts during a
single branch-and-bound run of the solver, so we read the time to
tolerance from the solver log, which excludes the model build of at most
2 seconds. This favors the DRO solve, since the times of the tests include
the model build.
Our code and all results are publicly available \citep{betz2026droscreen}.

\subsection{Gain from a distributionally robust decision}%
\label{sec:study-alt-decomposition}

A first indication of whether robustness matters is the difference
$\DEEV(x_0)-\RP(\hat P)$ between the worst-case expected cost of the nominal
decision and its nominal cost, which steps~(1) and~(2) of the tests
yield. By Corollary~\ref{prop:vdrs-zero}, it splits into the value $\VDRS(x_0)$ of the distributionally robust
solution, the value $\DVDI$ of distribution information, and the cost of
ambiguity $\DDS-\RP(\hat P)$. A distributionally robust decision removes
only the first. The other two remain for every decision.
Table~\ref{tab:study-alt-decomposition} displays the medians over all
instances of the test bed and of unit commitment, and over the 15 facility
location instances with a finite $\DEEV(x_0)$ and a finished DRO solve.
For $\VDRS(x_0)$, we use the best upper bound on $\DRP$ from the DRO solve,
also if it stops at the time limit. For $\DDS$, we use a
lower bound $\DDS^-$, from stochastic solves at the maximizers of the
restricted master problem with all candidates and the DRO decision on the
test bed and the 6-bus system, and from the largest $\RP(P_k)$ of the
tests on IEEE~118 and in facility location.

\begin{table}[htbp]
\centering
\caption{Median and range of the difference $\DEEV(x_0)-\RP(\hat P)$ and
median shares of its three parts in the decomposition~\eqref{eq:split}. Up to
the solver tolerances, the shares of $\VDRS$ and $\DDS-\RP(\hat P)$ are
lower bounds and the share of $\DVDI$ is an upper bound.}%
\label{tab:study-alt-decomposition}
{\small\setlength{\tabcolsep}{3.5pt}\renewcommand{\arraystretch}{1.2}
\begin{tabular}{@{}>{\raggedright\arraybackslash}p{.23\linewidth}lrrrrr@{}}
\toprule
 & & & Difference & \multicolumn{3}{c}{Share of the difference (\%)}\\
\cmidrule(l){5-7}
Study & Set & Inst. & (\% of $\RP(\hat P)$) & $\VDRS$ & $\DVDI$ & $\DDS-\RP(\hat P)$\\
\midrule
Test bed, $h=0$ & KS & 160 & 14.1 (4.4--38.6) & 13.9 & 0.0 & 86.1\\
Test bed, $h=\bar a/2$ & KS & 160 & 15.7 (6.1--42.6) & 7.8 & 0.0 & 92.2\\
Unit commitment, IEEE 118 & KL & 81 & 0.86 (0.17--5.2) & 4.3 & 6.7 & 88.3\\
 & CVaR & 81 & 3.8 (0.81--10.4) & 10.4 & 7.4 & 81.9\\
Unit commitment, 6-bus & KL & 81 & 1.8 (0.18--16.0) & 10.9 & 0.1 & 87.0\\
 & CVaR & 81 & 9.2 (0.97--47.3) & 36.6 & 1.5 & 60.9\\
Facility location & Moments & 15 & 924 (33--29\,336) & 98.7 & 0.0 & 1.3\\
\bottomrule
\end{tabular}}
\end{table}

On the test bed and in unit commitment, the cost of ambiguity accounts for
a median of 61 to 92 percent of the difference, and a distributionally robust
decision removes at least 4 to 37 percent.
In percent of $\RP(\hat P)$, the median difference on the test bed is 15 and
the median gain 1.5. In unit commitment, the median gain lies between 0.03
and 0.13 for the IEEE~118 KL instances, where many DRO solves leave a gap,
and is 2.8 for the 6-bus CVaR instances.
Facility location is the exception. There, the worst-case expected cost of
the mean-value design is up to 294 times its nominal cost, and
$\VDRS(x_0)$ accounts for 99 percent of the difference in the median.
The difference thus overstates the gain on the test bed and in unit
commitment. To decide whether the gain exceeds $\delta$, the tests bound
$\VDRS(x_0)$ itself (Section~\ref{sec:study-alt-decisions}).

\subsection{Outcomes of the tests}%
\label{sec:study-alt-decisions}

For each study, we report the outcomes of the tests of
Section~\ref{sec:study-alt-methods} at both tolerances and how often they
avoid the DRO solve. At the 1 percent tolerance, they avoid it in most
instances of all three studies. We also report bounds on $\DVDI$, since retain and
replace are possible only if $\DVDI\le\delta$
(Section~\ref{sec:bounds-computation}).

\paragraph{Capacity test bed}
Without holding cost, the round under $\bar P$
ends all 160 runs in replace at both tolerances, so one stochastic solve and the worst-case evaluation of
its solution replace the DRO solve, as in variant~(A) of
Section~\ref{sec:capacity-example}, and the nominal solve is not needed.
Since most problems have no such distribution, all further outcomes on
the test bed, including Table~\ref{tab:study-alt-tb-decisions}, are those of
steps~(1) to~(4) without this round, also for $h=0$.
At a tolerance of 1 percent, the tests avoid the DRO solve in 314
of 320 runs. They retain the nominal capacities in 110 runs and replace them
in 204. The other six end in improve and require the DRO solve.
At the 0.1 percent tolerance, they retain the nominal capacities in 19 runs,
replace them in 264, end in improve in 32, and leave five open.
Over all runs, $\VDRS(x_0)$ shrinks with
$N$, from a median of 5.6 percent of $\RP(\hat P)$ for $N=20$ to 0.4 percent for $N=250$.
At the 1 percent tolerance, most runs end in replace for $N\le100$
and in retain for $N=250$.

\begin{table}[htbp]
\centering
\caption{Outcomes of the tests on the capacity test bed over all $N$, with
40 runs per row. Each entry lists the numbers of retain, replace, improve,
and open outcomes. The last two columns count the runs in which a lower
bound on $\DVDI$ exceeds 0.01 percent of $\RP(\hat P)$ and show the largest
such bound. For $h=0$, the round under $\bar P$ is omitted.}%
\label{tab:study-alt-tb-decisions}
{\small\setlength{\tabcolsep}{3.5pt}\renewcommand{\arraystretch}{1.2}
\begin{tabular}{@{}llccrr@{}}
\toprule
 & & \multicolumn{2}{c}{Outcomes} & \multicolumn{2}{c}{$\DVDI>0.01$\,\%}\\
\cmidrule(lr){3-4}\cmidrule(l){5-6}
Class & $h$ & $\delta=1$\,\% & $\delta=0.1$\,\% & Runs & Max.\ (\%)\\
\midrule
Linear, continuous & 0 & 20/20/0/0 & 0/40/0/0 & 0 & --\\
 & $\bar a/2$ & 23/17/0/0 & 0/38/2/0 & 0 & --\\
Three-piece, continuous & 0 & 4/36/0/0 & 0/40/0/0 & 0 & --\\
 & $\bar a/2$ & 9/27/4/0 & 0/27/13/0 & 0 & --\\
Linear, modular & 0 & 4/36/0/0 & 2/38/0/0 & 0 & --\\
 & $\bar a/2$ & 6/32/2/0 & 3/22/14/1 & 21 & 1.25\\
Three-piece, modular & 0 & 24/16/0/0 & 4/36/0/0 & 0 & --\\
 & $\bar a/2$ & 20/20/0/0 & 10/23/3/4 & 19 & 0.31\\
\bottomrule
\end{tabular}}
\end{table}

The holding cost has two effects.
First, the tests end in improve only with $h>0$.
With $h=0$, high demand is nearly the worst case for every capacity, so the
stochastic solve at the worst-case distribution of $x_0$ already returns a
decision within 0.1 percent of the robust optimum.
With $h>0$, the worst case depends on the capacity, and after three rounds,
the gap remains above the 0.1 percent tolerance in 32 runs for which $L$
shows that $x_0$ must change (variant~(C)).
Second, a lower bound on $\DVDI$ above 0.01 percent appears only with
modular capacities and $h>0$, in 40 of the 80 such runs, with a median of
0.13 percent and a maximum of 1.25 percent of $\RP(\hat P)$ (variant~(D)).
In all other runs, the upper bound on $\DVDI$ is at most 0.02 percent.
On the test bed, the tests thus require the DRO solve only with holding
cost, where the worst case depends on the capacity, in 6 of 160 runs at the
1 percent tolerance and in 37 at the 0.1 percent tolerance.

\paragraph{Unit commitment}
In unit commitment, the tests retain the nominal decision at
the 1 percent tolerance in all 81 KL instances and in
56 of the 81 CVaR instances. Of the others, 21 end in replace, all by
$x_4$, which keeps the nominal commitment and changes only the output of
the 35 units, two in improve, and two stay open.
A lower bound on $\VDRS(x_0)$ grows with the error scale,
from a median of 0.02 to 0.04 percent of $\RP(\hat P)$ for the
KL balls and from 0.2 to 0.8 percent for the CVaR
sets, with a maximum of 1.8 percent.
At $\delta =$ 0.1 percent, the tests decide 78 of the 81 KL instances,
45 with retain and 33 with replace, and show for 75 of the 81 CVaR
instances that $x_0$ must change.
On the 6-bus system, the lower bound on $\DVDI$ exceeds 0.01 percent of
$\RP(\hat P)$ in 11 of 162 instances, with a maximum of 0.075 percent.
The upper bound has a median of 0.05 percent and exceeds 0.11 percent only
for CVaR sets, with a maximum of 0.75 percent, because the restricted
master that bounds $\DDS$ stops after 30 iterations.
In unit commitment, the tests thus avoid the DRO solve in 158 of 162
instances at the 1 percent tolerance, but at 0.1 percent they require it
for all CVaR instances.

\paragraph{Facility location}
In facility location, the tests decide 19 of the 24 published instances
within the limit. On four of the other five, the worst-case evaluation of
the mean-value design does not finish.
On all 19, $\VDRS(x_0)$ is at least 33 percent of $\RP(\hat P)$, and
the tests end in replace at both tolerances.
On the 14 instances where the DRO solve also finishes, the first
candidate, the stochastic solution at the worst-case distribution of $x_0$,
is the DRO decision, and the largest lower bound $\RP(P_k)$ is within
0.015 percent of $\DRP$. Thus, $\DVDI$ is zero up to the solver tolerance.
Of the two case study instances, the one with four states ends in replace
at both tolerances. The one with one state ends in replace at the 1 percent
tolerance and in improve at 0.1 percent, and the restricted master yields
a lower bound on $\DVDI$ of 0.014 percent of $\RP(\hat P)$.
In facility location, the tests thus avoid the DRO solve wherever they
finish within the limit, except for this instance at the 0.1 percent
tolerance.

\subsection{Computation time}%
\label{sec:study-alt-time}

\begin{figure}[htbp]
\centering
\includegraphics[width=0.94\linewidth]{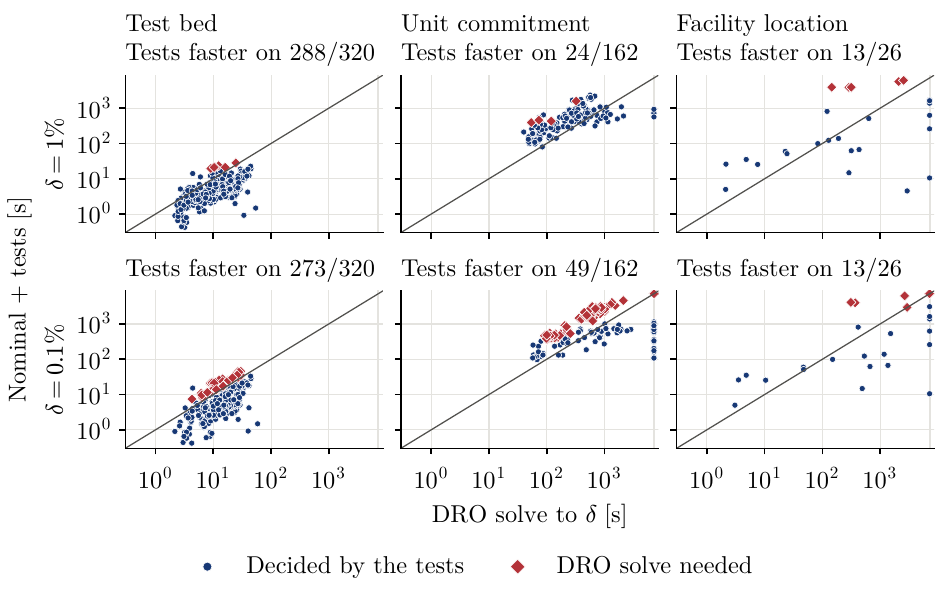}
\caption{Time of the nominal solve and the tests (plus the DRO solve
where the tests do not decide) against the time until the DRO solve
reaches the tolerance, one point per instance. Below the diagonal the
tests are faster. Points at the right edge are DRO solves that did not
reach the tolerance within 3600 seconds. On the test bed with $h=0$, the
tests start with the round under $\bar P$.}%
\label{fig:study-alt-scatter}
\end{figure}

\begin{figure}[htbp]
\centering
\includegraphics[width=0.94\linewidth]{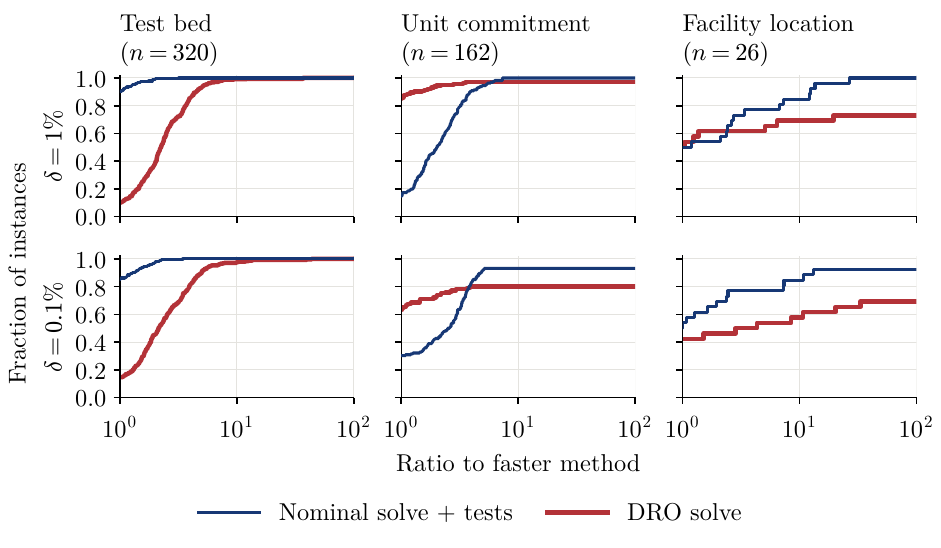}
\caption{Performance profiles of the nominal solve and the tests (plus the
DRO solve where the tests do not decide) and of the DRO solve to the
tolerance, per group; same instances as in
Figure~\ref{fig:study-alt-scatter}.}%
\label{fig:study-alt-time-profiles}
\end{figure}

Avoiding the DRO solve pays off only if the nominal solve and the tests
take less time than the DRO solve.
Figure~\ref{fig:study-alt-scatter} compares these computation times per instance,
Figure~\ref{fig:study-alt-time-profiles} summarizes them as performance
profiles \citep{dolan2002profiles}, and Table~\ref{tab:study-alt-sgm}
reports shifted geometric means with a shift of 10 seconds, which limits
the influence of very short times.
A test run that reaches the limit counts with 3600 seconds, and a DRO
solve that does not reach $\delta$ within the limit counts as unsolved in
the profiles and with 3600 seconds in the means.

Across the three studies, the tests can only be faster when the DRO solve
takes markedly longer than the nominal solve, since they need the nominal
solve, one worst-case evaluation, and at least one further stochastic
solve.
Apart from the round under $\bar P$, which needs no nominal solve, they
are never faster when the DRO solve takes less time than the nominal
solve, faster in 9 percent of the runs in which it takes one to two times
as long, and faster in 70 percent of those in which it takes three to five
times as long.
The ratio of the two solve times depends on the support that the DRO
problem accounts for, the type of ambiguity set, and the method that
solves it.
Facility location has the largest ratios and the largest spread.

\paragraph{Capacity test bed}
On the test bed, the tests are faster than the DRO solve on 288 of the
320 runs at $\delta =$ 1 percent and on 273 at $\delta =$ 0.1 percent.
Without holding cost, the round under $\bar P$ alone takes 3.7 seconds
in the shifted geometric mean, against 10.6 and 12.2 seconds for the DRO
solve at the 1 and 0.1 percent tolerances, and it is faster on 157 and 159
of the 160 runs, respectively.
With holding cost, the DRO solve takes a median of 6.0 and 7.1 times the
nominal solve time at the two tolerances, and the nominal solve and tests
together take 2.8 and 5.3 times. The tests are faster on 131 and 114 of
the 160 runs, respectively.
On the test bed, the tests thus save time in most runs, since the DRO
solve takes several times as long as the nominal solve.

\paragraph{Unit commitment}
In unit commitment, the tests are faster on 24 of 162 instances at
the 1 percent tolerance and on 49 at the 0.1 percent tolerance.
At the stricter tolerance, 32 DRO solves do not reach the tolerance within
the time limit, while the tests decide 78 of the 81 KL instances.
For the CVaR sets, the DRO solve is still needed after the tests (red
diamonds above the diagonal in Figure~\ref{fig:study-alt-scatter}).
At the 1 percent tolerance, the DRO solve takes only 1.5 times as long as
the nominal solve in the median, so the tests rarely save time there,
although they avoid the DRO solve in most instances.

\paragraph{Facility location}
In facility location, the tests are faster on 13 of 26 instances at both
tolerances, among them all six on which the DRO solve does not reach the
1 percent tolerance within the time limit.
On the single-state case study instance, the tests take 5 seconds and the
DRO solve takes 2945 seconds.
On the smallest instances, the DRO solve needs only seconds, and on five
instances with 30 or 50 customers, the tests do not decide within 3600
seconds, while the DRO solve reaches the 1 percent tolerance in 146 to
2551 seconds.
In facility location, the tests thus save time on the instances that are
hardest for the DRO solve, but the worst-case evaluation of the mean-value
design can take longer than the DRO solve.

\begin{table}[htbp]
\centering
\caption{Shifted geometric means of the computation times in seconds, with
the number of instances not solved to the tolerance within the limit in
brackets. On the test bed with $h=0$, the tests start with the round under
$\bar P$.}%
\label{tab:study-alt-sgm}
{\small\setlength{\tabcolsep}{3.5pt}\renewcommand{\arraystretch}{1.2}
\begin{tabular}{@{}lrrrrr@{}}
\toprule
 & & \multicolumn{2}{c}{$\delta=1$\,\%} & \multicolumn{2}{c}{$\delta=0.1$\,\%}\\
\cmidrule(lr){3-4}\cmidrule(l){5-6}
Study & Inst. & Nominal + tests & DRO solve & Nominal + tests & DRO solve\\
\midrule
Test bed & 320 & 5.8 & 12.3 & 7.7 & 14.4\\
Unit commitment & 162 & 448.7 & 248.2 (5) & 788.6 (11) & 594.8 (32)\\
Facility location & 26 & 227.5 & 315.7 (6) & 288.7 (2) & 536.7 (8)\\
\bottomrule
\end{tabular}}
\end{table}
\section{Conclusions}%
\label{sec:conclusion}

A large difference between the worst-case expected cost of the nominal
decision and its nominal cost does not by itself justify a distributionally
robust decision.
The difference splits into the value $\VDRS$ of the distributionally robust
solution, the value $\DVDI$ of distribution information, and the cost of
ambiguity (Corollary~\ref{prop:vdrs-zero}).
Only $\VDRS$ depends on the decision.
These quantities follow the classical ones of stochastic programming, and we
arranged them in a taxonomy by the information available
(Section~\ref{sec:taxonomy}).

A decision maker can use these quantities to choose whether to keep the
nominal decision, to solve one stochastic problem instead of the DRO
problem, or to consider collecting
additional data (Sections~\ref{sec:bounds-computation}
and~\ref{sec:ggdd-zero}).
Whether a finite batch is worth its cost has to be assessed separately under
a predictive distribution (Appendix~\ref{app:finite-batches}).
Bounds from candidate decisions, stochastic solves, or the radius assess
$\VDRS$ before the DRO problem is solved.
A distribution that is worst for every decision reduces the DRO problem to
one stochastic problem, and for ordered costs it is given in closed form for
several ambiguity sets (Example~\ref{ex:dominating}).
If $\DVDI>0$ and $\mP$ contains the true distribution, additional
observations improve the guarantee by at least $\DVDI$ in the limit.

In the computational study (Section~\ref{sec:study-alt}), most of this
difference was the cost of ambiguity, except in facility location.
At a tolerance of 1 percent, the tests avoided the DRO solve in 98 percent
of the test bed runs, in 158 of 162 unit commitment instances, and in 21
of 26 facility location instances.
They saved time where the DRO solve took several times as long as the
nominal solve, as in most test bed runs and on all 11 published instances
on which the DRO solve did not reach 1 percent within the time limit.

Future work could identify common worst-case distributions for Wasserstein
balls of finite order and divergence sets, quantify the value of a finite
batch of observations beyond finite support
(Remark~\ref{rem:finite-batches}), and extend the analysis to other risk
measures and to decision-dependent ambiguity sets.
A further step is to compare the tests with cutting-surface methods
stopped at the tolerance.

\section*{Acknowledgements}
The authors gratefully acknowledge the scientific support and HPC resources provided by the Erlangen National High Performance Computing Center (NHR@FAU) of the Friedrich-Alexander-Universit\"at Erlangen-N\"urnberg (FAU). The hardware is partially funded by the German Research Foundation (DFG).

\section*{Statements and Declarations}
\subsection*{Funding}
The Federal Ministry for Economic Affairs and Energy (BMWE) funded this work through the KoPF project (grant 20Q2221B) and the ProFlexGrid project (grant 03EI1118A).

\subsection*{Competing interests}
The authors have no competing interests to declare that are relevant to the content of this article.

\subsection*{Availability of data and materials}
The code, instance lists, raw computational results, and evaluation scripts are publicly available on Zenodo \citep{betz2026droscreen}. The code of the two published studies is not included. A script in the archive retrieves it from the repositories of its authors.

\subsection*{Use of generative artificial intelligence}
The authors formulated the research questions, developed and assessed the mathematical arguments, designed and interpreted the computational study, and revised the manuscript. OpenAI ChatGPT/Codex and Anthropic Claude assisted with literature searches, linguistic editing, code development, and data visualization. The authors critically reviewed and edited the resulting material and take full responsibility for the content of the work.

\subsection*{Author contributions}
Kevin-Martin Aigner: Conceptualization, Methodology, Formal analysis, Writing (original draft), Writing (review and editing), Supervision, Funding acquisition. Martin Betz: Conceptualization, Methodology, Software, Investigation, Visualization, Writing (original draft), Writing (review and editing), Project administration. Florian R\"osel: Conceptualization, Methodology, Software, Formal analysis, Investigation, Writing (original draft), Writing (review and editing), Supervision. Lars Weidner: Conceptualization, Methodology, Formal analysis, Validation, Visualization, Writing (original draft), Writing (review and editing).

\clearpage
\appendix
\renewcommand{\thesection}{\Alph{section}}
\numberwithin{equation}{section}
\numberwithin{figure}{section}
\numberwithin{table}{section}
\makeatletter
\def\ejor@prefix@section{\appendixname~}
\let\ejor@original@seccntformat\@seccntformat
\renewcommand{\@seccntformat}[1]{%
  \ifcsname ejor@prefix@#1\endcsname
    \csname ejor@prefix@#1\endcsname
  \fi
  \ejor@original@seccntformat{#1}}
\makeatother

\renewcommand{\thesection}{\Alph{section}}
\numberwithin{equation}{section}
\numberwithin{figure}{section}
\numberwithin{table}{section}
\section{Acronyms}\label{app:acronyms}
Table~\ref{tab:acronyms} lists the acronyms of the comparison quantities in
the taxonomy of Section~\ref{sec:taxonomy}, grouped as in
Table~\ref{tab:taxonomy}. Here $z\in X$ is a fixed decision and $P$ a
distribution on $\mS$.

\begin{table}[htbp]
\centering
\caption{Acronyms of the comparison quantities.}\label{tab:acronyms}
{\small\setlength{\tabcolsep}{4pt}\renewcommand{\arraystretch}{1.22}
\begin{tabular}{@{}p{0.12\linewidth}p{0.38\linewidth}p{0.44\linewidth}@{}}
\toprule
Acronym & Name & Definition\\\midrule
\multicolumn{3}{@{}l}{\emph{Known distribution $P$}}\\
RP & Recourse problem value & $\inf_{x\in X}\E_P[f(x,s)]$\\
WS & Wait-and-see value & $\E_P\left[\inf_{x\in X}f(x,s)\right]$\\
EEV & Expected evaluation value & $\E_P[f(z,s)]$\\
EVPI & Expected value of perfect information & $\RP(P)-\WS(P)$\\
VSS & Value of the stochastic solution & $\EEV(P,\bar x_P)-\RP(P)$, for a mean-value decision $\bar x_P$\\
\midrule
\multicolumn{3}{@{}l}{\emph{Ambiguity set $\mP$}}\\
DWS & Distribution-disclosed wait-and-see value & $\sup_{P\in\mP}\WS(P)$\\
DDS & Distribution-disclosed stochastic value & $\sup_{P\in\mP}\RP(P)$\\
DEEV & Distributionally robust expected evaluation value & $\sup_{P\in\mP}\E_P[f(z,s)]$\\
DRP & Distributionally robust problem value & $\inf_{x\in X}\DEEV(x)$\\
VDRS & Value of the distributionally robust solution & $\DEEV(z)-\DRP$\\
DVPI & Distributionally robust value of perfect information & $\DRP-\DWS$\\
DVDI & Distributionally robust value of distribution information & $\DRP-\DDS$\\
\bottomrule
\end{tabular}}
\end{table}
\section{Proofs}%
\label{app}\label{app:proofs}\label{app:core-theory}

This appendix contains the proofs for
Sections~\ref{sec:bounds-computation} and~\ref{sec:ggdd-zero}.
Assumption~\ref{ass:standing} applies throughout.

\subsection{Bounds from the radius}%
\label{app:decision-bound-proofs}

\begin{proof}[Proof of Proposition~\ref{thm:rates}]
Let $g$ have finite sensitivity $V_d(g)$.
Since $P$ and $\hat P$ lie in $\mathcal M$, the
definition~\eqref{eq:sensitivity-definition} of $V_d(g)$ implies
$\E_P[g]-\E_{\hat P}[g]\le V_d(g)\,d(P,\hat P)\le V_d(g)\,r$ for every
$P\in\mP$.

(a) For $g=f(\hat x^*,\cdot)$, the nominal cost is
$\E_{\hat P}[f(\hat x^*,s)]=\RP(\hat P)$, and taking the supremum over
$P\in\mP$ yields $\DEEV(\hat x^*)-\RP(\hat P)\le V_{\hat x^*}r$.
Since $\hat P\in\mP$, Proposition~\ref{thm:dro-chain} implies
$\RP(\hat P)\le\DDS\le\DRP\le\DEEV(\hat x^*)$.
Each of $\VDRS(\hat x^*)=\DEEV(\hat x^*)-\DRP$, $\DVDI=\DRP-\DDS$, and
$\DRP-\RP(\hat P)$ is therefore at most $\DEEV(\hat x^*)-\RP(\hat P)$.

(b) Let $B$ denote the right-hand side of the bound.
Since $\E_{\hat P}[g_x]=\RP(\hat P)-\EEV(\hat P,x)=-m_{\hat P}(x)$,
\[
 \E_P[g_x]=\E_{\hat P}[g_x]+\bigl(\E_P[g_x]-\E_{\hat P}[g_x]\bigr)
 \le V_d(g_x)\,r-m_{\hat P}(x)\le B
\]
for every $P\in\mP$ and $x\in X$.
Hence $\EEV(P,\hat x^*)\le\EEV(P,x)+B$ for every $x\in X$, and therefore
$\EEV(P,\hat x^*)\le\RP(P)+B$.
Taking the supremum over $P\in\mP$ yields $\DEEV(\hat x^*)\le\DDS+B$, that
is, $\VDRS(\hat x^*)+\DVDI\le B$.
Both terms are nonnegative, so each is at most $B$.
\end{proof}

\begin{lemma}[Linear growth of the nominal margin]\label{lem:linear-growth}
Let $\varphi(x)=\E_{\hat P}[f(x,s)]$ for $x\in X$ and $\varphi(x)=\infty$
otherwise, and let $\varphi$ be convex and piecewise linear with polyhedral
domain $X$ and unique minimizer $\hat x^*$.
Then there is a $\kappa>0$ with $m_{\hat P}(x)\ge\kappa\|x-\hat x^*\|$ for
every $x\in X$.
\end{lemma}

\begin{proof}
If $X=\{\hat x^*\}$, every $\kappa>0$ satisfies this.
Otherwise, let $T$ be the tangent cone of $X$ at $\hat x^*$.
For every $d\in T\setminus\{0\}$, by polyhedrality, there is a $t_d>0$ such that
$\varphi$ is finite and affine on
$\{\hat x^*+td:0\le t\le t_d\}$.
The directional derivative $\varphi'(\hat x^*;d)$ is positive, since a
nonpositive value would contradict minimality or uniqueness.
Since $\varphi$ is convex and piecewise linear, so is
$\varphi'(\hat x^*;\cdot)$ on $T$.
Hence it is lower semicontinuous and positively homogeneous, and it
attains a positive minimum $\kappa$ on the compact set
$T\cap\{d:\|d\|=1\}$.
By convexity,
$m_{\hat P}(x)=\varphi(x)-\varphi(\hat x^*)\ge\varphi'(\hat x^*;x-\hat x^*)
\ge\kappa\|x-\hat x^*\|$ for every $x\in X$.
\end{proof}

For a two-stage linear program with polyhedral $X$ and a finite nominal
distribution, the
recourse cost is convex and piecewise linear in $x$ for each scenario, so
$\varphi$ has the form of Lemma~\ref{lem:linear-growth} whenever its
minimizer is unique.

\begin{lemma}[Sensitivity for the KS distance]%
\label{lem:ks-sensitivity}\label{app:data-profiles}\label{sec:calibration}
Let $\mS=\{s_1,\dots,s_n\}$ with $s_1<\cdots<s_n$, and let $d$ be the KS
distance $d(P,Q)=\max_j|F_P(s_j)-F_Q(s_j)|$, where $F_P$ and $F_Q$ are the
cumulative distribution functions of $P$ and $Q$.
Then $V_d(g)\le\sum_{j<n}|g(s_{j+1})-g(s_j)|$ for every function $g$ on
$\mS$.
\end{lemma}

\begin{proof}
Let $g_j=g(s_j)$.
Since $F_P(s_n)=F_Q(s_n)=1$, summation by parts yields
\[
 |\E_P[g]-\E_Q[g]|
 =\Bigl|\sum_{j<n}(g_{j+1}-g_j)\bigl(F_P(s_j)-F_Q(s_j)\bigr)\Bigr|
 \le\sum_{j<n}|g_{j+1}-g_j|\,d(P,Q)
\]
for all distributions $P$ and $Q$ on $\mS$, and the bound on $V_d(g)$
follows from~\eqref{eq:sensitivity-definition}.
\end{proof}
\subsection{Worst-case distributions and minimax theorems}%
\label{app:ggdd-proofs}

\begin{proof}[Proof of Proposition~\ref{prop:saddle-test}]
(a) By Proposition~\ref{thm:dro-chain}, $\DVDI=\DRP-\DDS\le\DRP-\RP(\bar P)$.
If $\RP(\bar P)=\DRP$, then $\DVDI=0$, and every distributionally robust
optimizer $x$ has
$\E_{\bar P}[f(x,s)]\le\DEEV(x)=\DRP=\RP(\bar P)$, so it minimizes
$\E_{\bar P}[f]$.
A unique minimizer is therefore the distributionally robust optimizer.

(b) Let $P$ attain $\DDS=\DRP$.
Then $\RP(P)=\DRP$ and
$\DRP=\RP(P)\le\E_P[f(x_{\mathrm R},s)]\le\DEEV(x_{\mathrm R})=\DRP$,
so $P\in\mathcal W$.

(c) By definition, $\DDS$ is at most the supremum of
$m(P)=\min\{\E_P[f(x_{\mathrm R},s)],\E_P[f(\bar x,s)]\}$, which proves the
first inequality.
Both expectations are weakly upper semicontinuous in $P$
\citep[Proposition~3.3]{kuhn2025dro}, hence so is $m$, and $m$ attains its
maximum over the weakly compact set $\mP$ at some $P'$.
If $m(P')\ge\DRP$, then $\E_{P'}[f(x_{\mathrm R},s)]\ge\DRP$, so
$P'\in\mathcal W$, and $\E_{P'}[f(\bar x,s)]\ge\DRP=\E_{P'}[f(x_{\mathrm R},s)]$,
which contradicts the assumption.
Hence $m(P')<\DRP$.

(d) Parts~(a) to~(c) use only $\DEEV(x_{\mathrm R})=\DRP$ and hold for every
distributionally robust optimizer.
Let the supremum defining $\DDS$ be attained, suppose $\DVDI=0$, and let
$P^\circ$ maximize $\RP$.
For every distributionally robust optimizer $x$,
$\DRP=\RP(P^\circ)\le\E_{P^\circ}[f(x,s)]\le\DEEV(x)=\DRP$, so $P^\circ$ lies in the
intersection of the sets of worst-case distributions, which is therefore
nonempty.
The second statement of~(d) follows by contraposition.
\end{proof}

\begin{proof}[Proof of Proposition~\ref{prop:ordered-costs}]
Let $g$ be nondecreasing and integrable under $P\in\mP$ and $\bar P$.
Then
$\E_P[g]=\int_0^\infty P\{g>t\}\,dt-\int_{-\infty}^0\bigl(1-P\{g>t\}\bigr)\,dt$,
and every set $\{g>t\}$ is an upper set, so $\E_{\bar P}[g]\ge\E_P[g]$.

(a) For $g=f(x,\cdot)$, this yields $\E_{\bar P}[f(x,s)]\ge\E_P[f(x,s)]$ for
every $P\in\mP$, so $\E_{\bar P}[f(x,s)]=\DEEV(x)$ since $\bar P\in\mP$.

(b) The lower bound holds since $\bar P\in\mP$.
Let $u$ be measurable and nondecreasing with $\sup_s|c(s)-u(s)|\le e$.
For every $P\in\mP$,
$\E_P[c]\le\E_P[u]+e\le\E_{\bar P}[u]+e\le\E_{\bar P}[c]+2e$.
Taking the supremum over $P$ and the infimum over $u$ yields the upper bound.
With $c=c_{\bar P}$,
$\RP(\bar P)\le\DDS\le\DRP\le\DEEV(x_{\bar P})\le\RP(\bar P)+2\zeta(c_{\bar P})$,
which implies both bounds in~\eqref{eq:nearly-monotone-optimum}.

It remains to show the formula for $\zeta$ on $\mS\subseteq\R$ with its
Borel $\sigma$-algebra stated after Proposition~\ref{prop:ordered-costs}.
Let $D=\sup_{s<s'}(c(s)-c(s'))^+$.
Every nondecreasing $u$ satisfies $c(s)-c(s')\le2\sup|c-u|$ for $s<s'$, so
$\zeta(c)\ge D/2$, which proves the formula for $D=\infty$.
For $D<\infty$, $A(s)=\sup_{s'\le s}c(s')$ and $B(s)=\inf_{s'\ge s}c(s')$ are
nondecreasing, hence measurable, with $B\le c\le A$ and $A-B\le D$, so
$u=(A+B)/2$ satisfies $\sup|c-u|\le D/2$.
\end{proof}

\begin{proof}[Details for Example~\ref{ex:dominating}]
On $\mS\subseteq\R$, the upper sets are $\mS\cap(t,\infty)$ and
$\mS\cap[t,\infty)$, so domination means $F_{\bar P}\le F_P$, together with
the same inequality for left limits, which follows from the pointwise one.

(a) The function $\bar F$ in~\eqref{eq:ordered-worst-distribution},
with $\bar F(s_{\max})=1$, is the distribution function of the distribution
that results from $\hat P$ by moving its lowest mass $r$ to
$s_{\max}$, or all mass if $r\ge1$.
It satisfies $|\bar F-\hat F|\le r$ and lies in the KS band and in
the total-variation ball.
Every $P$ in the KS band has $F_P\ge\max\{\hat F-r,0\}=\bar F$
below $s_{\max}$.
Every $P$ in the total-variation ball has
$P(\mS\cap(t,\infty))\le\min\{\hat P(\mS\cap(t,\infty))+r,1\}$, which
is again $F_P\ge\bar F$.

(b) In the CVaR set, $P(\mathcal T)\le\min\{\hat P(\mathcal T)/\alpha,1\}$
for every $\mathcal T$.
The distribution retains the upper $\alpha$-tail of $\hat P$ and
rescales its mass by $1/\alpha$.
At a boundary atom, it retains only the mass needed to make the tail mass
$\alpha$ before rescaling.
For $\alpha<1$, the boundary is a $(1-\alpha)$-quantile.
For $\alpha=1$, the distribution is $\hat P$.
This distribution attains the bound for every upper set and has the
distribution function in~\eqref{eq:ordered-worst-distribution-cvar}.

(c) Let $b$ be the upper corner of the closed box, with $b=+\infty$
for $\mS=\R^k$, and $\bar s=\min\{\hat s+r\mathbf 1,b\}$.
Then $\bar s\in\mS$ and $\|\bar s-\hat s\|_\infty\le r$, so $\bar P$
lies in the set.
For $P$ in the set and a coupling with $\|s-\hat s\|_\infty\le r$,
we have $s\le\hat s+r\mathbf 1$ and $s\le b$, so $s\le\bar s$
almost surely.
If $s\in\mathcal T$ for an upper set $\mathcal T$, then $\bar s\in\mathcal T$, so $P(\mathcal T)\le\bar P(\mathcal T)$.
\end{proof}

\begin{proof}[Proof of Proposition~\ref{thm:ggdd-convex}]
The function $\phi(x,P)=\E_P[f(x,s)]$ is quasiconvex and lower semicontinuous in
$x\in X$ and affine in $P\in\mP$.
Sion's theorem \citep{sion1958} requires a convex subset of a topological
vector space on each side, one of them compact, lower semicontinuity and
quasiconvexity of $\phi(\cdot,P)$, and upper semicontinuity and
quasiconcavity of $\phi(x,\cdot)$.
Since $\phi$ is affine in $P$, it is quasiconcave in $P$, and in each case
the topology makes it upper semicontinuous in $P$.

(a) Equip the linear span of $\mP$, a space of finite signed measures,
with the coarsest topology in which the linear maps
$\mu\mapsto\int f(x,s)\,\mathrm d\mu(s)$, $x\in X$, are continuous.
It is a vector topology, and $\phi(x,\cdot)$ is continuous.
With $X$ compact, Sion's theorem yields
$\min_{x\in X}\sup_{P\in\mP}\phi(x,P)=\sup_{P\in\mP}\min_{x\in X}\phi(x,P)$,
which is $\DRP=\DDS$ with the infimum defining $\DRP$ attained.

(b) The weak topology of probability measures is induced by the vector
topology $\sigma(\mathcal M_\pm,C_b)$ on the finite signed Borel measures
$\mathcal M_\pm$ on $\mS$.
If $f(x,\cdot)$ is upper semicontinuous and bounded above, $\phi(x,\cdot)$ is
weakly upper semicontinuous \citep[Proposition~3.3]{kuhn2025dro}.
With $\mP$ weakly compact, Sion's theorem yields
$\inf_{x\in X}\max_{P\in\mP}\phi(x,P)=\max_{P\in\mP}\inf_{x\in X}\phi(x,P)$.
The map $P\mapsto\RP(P)$ is an infimum of weakly upper semicontinuous
functions and hence weakly upper semicontinuous, so its supremum over the
compact set $\mP$ is attained.
\end{proof}
\section{Computational details}%
\label{app:computational-details}

This appendix shows how the comparison quantities are computed for finite
supports and how the worst-case expected cost over a KS band is evaluated
exactly.

\subsection{Finite decision and scenario sets}\label{app:finite-disclosure}
Let $X=\{x_1,\ldots,x_I\}$ and $\mS=\{s_1,\ldots,s_n\}$ be finite, and let
$F_{ij}=f(x_i,s_j)$, $F_i=(F_{i1},\ldots,F_{in})^\top$, and
$v_j=\min_iF_{ij}$.
We identify distributions on $\mS$ with vectors in the probability simplex
$\Delta_n$, write $\hat p$ for $\hat P$, and let $\mP\subseteq\Delta_n$ be a
nonempty polytope.
Then $\psi(a)=\max_{p\in\mP}a^\top p$ is the value of a linear program
(LP), and
\begin{equation}\label{eq:finite-joint-extraction}
 \DEEV(x_i)=\psi(F_i),\quad \DRP=\min_i\psi(F_i),\quad
 \DWS=\psi(v),\quad \DDS=\max_{p\in\mP}\min_iF_i^\top p.
\end{equation}
{\sloppy
Computing the matrix $F$ requires $In$ evaluations of $f$.
Afterwards, $I+1$ LPs yield $\DEEV(x_1),\ldots,\DEEV(x_I)$ and $\DWS$, and
$\DRP$ is the smallest of the values $\DEEV(x_i)$.
One further LP yields $\DDS$ as the largest $t$ with $t\le F_i^\top p$ for
$i=1,\ldots,I$ and $p\in\mP$.
The nominal values are $\RP(\hat P)=\min_iF_i^\top\hat p$ and
$\WS(\hat P)=v^\top\hat p$, and the derived quantities of
Definition~\ref{def:disclosure-gaps} are differences of these values.\par}
\subsection{Exact evaluation of a KS band}%
\label{app:computational-algorithms}

On a finite ordered support, the worst-case expected cost over a KS band
can be computed without solving an LP.
Let $\mS=\{s_1,\ldots,s_n\}$ with $s_1<\cdots<s_n$, let $\hat p_j$ be the
probability of $s_j$ under $\hat P$, and let $\hat F_j=\sum_{k\le j}\hat p_k$.
A distribution $p$ with cumulative probabilities $F_j=\sum_{k\le j}p_k$
lies in the KS band of radius $r$ if and only if $\ell_j\le F_j\le u_j$ for
$j=1,\ldots,n$, where
\[
 \ell_j=\max\{0,\hat F_j-r\},\qquad u_j=\min\{1,\hat F_j+r\}
 \qquad\text{for }j<n,
\]
$\ell_0=u_0=0$, and $\ell_n=u_n=1$.
For a cost vector $g\in\R^n$, for instance $g_j=f(x,s_j)$, the
worst-case expected cost over the band is
\begin{equation}\label{eq:ks-quantile-support}
 S(g)=\max_{p\in\mP}g^\top p=\int_0^1\max_{j\in J(t)}g_j\,dt,
 \qquad J(t)=\{j:\ell_{j-1}<t\le u_j\}.
\end{equation}
This is the finite case of the random-set representation of p-boxes in
\citet[Section~2.2]{utkin2009pboxes}, since the KS band is the p-box with
lower and upper distribution functions $\ell$ and $u$.
The set $J(t)$ contains the scenarios that can be the $t$-quantile of a
distribution in the band, and the integral selects at every level $t$ the
most expensive of them.
The smallest expected cost over the band is $-S(-g)$.

The integrand in~\eqref{eq:ks-quantile-support} is piecewise constant and
changes only at the levels $\ell_{j-1}$ and $u_j$.
A sweep over these levels in increasing order keeps the eligible indices
in a heap ordered by $g_j$, with ties broken by the smaller index.
At each level $a<1$, the indices with $\ell_{j-1}=a$ enter the heap, the
indices with $u_j\le a$ are removed once they reach its top, and the
probability up to the next level is assigned to the top of the heap.
Each index enters and leaves the heap at most once, so the sweep takes
$O(n\log n)$ time and $O(n)$ memory.
\begin{proof}[Proof of~\eqref{eq:ks-quantile-support}]
Every $p\in\mP$ has the quantile function $q(t)=\min\{j:F_j\ge t\}$ for
$t\in(0,1]$, and $\E_p[g]=\int_0^1g_{q(t)}\,dt$.
Since $F_{q(t)-1}<t\le F_{q(t)}$, the bounds of the band imply
$\ell_{q(t)-1}<t\le u_{q(t)}$, so $q(t)\in J(t)$.
Hence $\E_p[g]$ is at most the integral in~\eqref{eq:ks-quantile-support}.

Conversely, $\ell$ and $u$ are nondecreasing, so $J(t)$ is a nonempty set of
consecutive indices whose smallest and largest elements are nondecreasing
in $t$; it contains the smallest $j$ with $u_j\ge t$.
Let $j(t)$ be the smallest maximizer of $g$ over $J(t)$, and let $t<t'$.
If $j(t)\in J(t')$, every index of $J(t')$ below $j(t)$ also lies in $J(t)$
and has a smaller cost, so $j(t')\ge j(t)$.
Otherwise, $j(t)$ lies below every index of $J(t')$.
Thus, $j(t)$ is nondecreasing.
Let $p_j$ be the length of $\{t:j(t)=j\}$, so that $F_j$ is the length of
$\{t:j(t)\le j\}$.
For $t\le\ell_j$, every index in $J(t)$ is at most $j$, and for $t>u_j$,
every index in $J(t)$ exceeds $j$.
Hence $\ell_j\le F_j\le u_j$, so $p\in\mP$, and
$\E_p[g]=\int_0^1g_{j(t)}\,dt$ attains the integral.
\end{proof}
\section{Data-driven ambiguity sets}%
\label{app:data-driven}

\subsection{Coverage and convergence}\label{app:data-driven-details}
For a confidence level $1-\beta$ with $\beta\in(0,1)$, a construction of an
ambiguity set $\mP_N$ from $N$ observations has finite-sample coverage if $(P^*)^N\{P^*\in\mP_N\}\ge1-\beta$ at
each prespecified $N$.
A KS band on an ordered support has this property at radius
$r_N=\sqrt{\log(2/\beta)/(2N)}$ \citep{dvoretzky1956,massart1990}.
Coverage at fixed sample sizes does not imply coverage at every size along
one sequence or after a data-dependent stopping rule.
If $P^*\in\mP_N$, then by definition $\RP(P^*)\le\DDS_N$,
$\WS(P^*)\le\DWS_N$, and $\E_{P^*}[f(x,s)]\le\DEEV_N(x)$ for all $x$,
including decisions selected from the sample. Under finite-sample coverage, these inequalities hold with probability
at least $1-\beta$ at each prespecified sample size.

\begin{proposition}[Convergence of the values]\label{prop:empirical-benchmarks}
Let $d(P,\hat P_N)\le r_N$ for every $P\in\mP_N$, with $d$ and the
sensitivities $V_x$ as in Section~\ref{sec:rates}.
Then $0\le\DEEV_N(x)-\EEV(\hat P_N,x)\le V_xr_N$ for every $x\in X$ and
$0\le\DDS_N-\RP(\hat P_N)\le V_{\hat x_N^*}r_N$.
If $X$ is finite, the observations are independent with distribution $P^*$,
every cost is integrable, $\max_xV_x<\infty$, and $r_N\to0$ almost surely,
then $\DDS_N$, $\DRP_N$, $\RP(\hat P_N)$, and
$\DEEV_N(\hat x_N^*)$ converge to $\RP(P^*)$ almost surely.
Under the same assumptions on the observations and the radius, for each
fixed $x$ with finite sensitivity and integrable cost,
$\DEEV_N(x)\to\E_{P^*}[f(x,s)]$ almost surely.
\end{proposition}
\begin{proof}
Since $\hat P_N\in\mP_N$, we have $\EEV(\hat P_N,x)\le\DEEV_N(x)$, and the
definition~\eqref{eq:sensitivity-definition} of $V_x$ yields
$\DEEV_N(x)\le\EEV(\hat P_N,x)+V_xr_N$.
This proves the first bound.
For the nominal decision $\hat x_N^*$, the nominal cost is
$\EEV(\hat P_N,\hat x_N^*)=\RP(\hat P_N)$, so
$\DEEV_N(\hat x_N^*)\le\RP(\hat P_N)+V_{\hat x_N^*}r_N$.
Together with the chain
$\RP(\hat P_N)\le\DDS_N\le\DRP_N\le\DEEV_N(\hat x_N^*)$ of
Proposition~\ref{thm:dro-chain}, this proves the second bound.
It also places $\DDS_N$, $\DRP_N$, and $\DEEV_N(\hat x_N^*)$ in the
interval $[\RP(\hat P_N),\RP(\hat P_N)+\bar Vr_N]$, where
$\bar V=\max_xV_x$.
For finite $X$, the strong law of large numbers yields
$\EEV(\hat P_N,x)\to\E_{P^*}[f(x,s)]$ almost surely for all $x\in X$
simultaneously, so the minimum $\RP(\hat P_N)$ converges to $\RP(P^*)$.
Since $r_N\to0$ almost surely, so do the values in the interval.
For a fixed $x$, the strong law and the first bound yield
$\DEEV_N(x)\to\E_{P^*}[f(x,s)]$ almost surely.
\end{proof}
Thus, $\DVDI_N\to0$ under these assumptions, without a coverage assumption.

For finite $X$, the critical radii of Section~\ref{sec:rates} give the
following statement for the nominal decision $\hat x_N^*$.

\begin{corollary}[Margin condition]\label{cor:collapse}
Let $X$ be finite, let every $V_x$ be finite, let the observations be drawn
independently from $P^*$, let every $f(x,\cdot)$ be integrable under $P^*$,
let $\E_{P^*}[f(x,s)]$ have a unique minimizer over $X$, and let $r_N\to0$ almost surely.
Then, with probability one, there is a sample size $N_0$ such that
$\hat x_N^*$ is distributionally robust optimal for every $N\ge N_0$.
\end{corollary}

\begin{proof}
If $X$ has only one element, it is always optimal.
Otherwise, let $x^*$ be the minimizer of $\E_{P^*}[f(x,s)]$ over $X$, and let
$\gamma>0$ be the smallest difference
$\E_{P^*}[f(x,s)]-\E_{P^*}[f(x^*,s)]$ over $x\ne x^*$.
By the strong law of large numbers, applied to the finitely many costs,
$\E_{\hat P_N}[f(x,s)]\to\E_{P^*}[f(x,s)]$ for every $x\in X$ almost surely.
On this event, every nominal cost lies within $\gamma/3$ of its limit for
large $N$, so $\hat x_N^*=x^*$ and $m_{\hat P_N}(x)\ge\gamma/3$ for every
$x\ne x^*$.
Since $V_d(g_x)\le V_{x^*}+V_x\le2\max_{y\in X}V_y$, every critical
radius is then at least $\gamma/(6\max_{y\in X}V_y)$, or infinite if all
sensitivities vanish.
As $r_N\to0$ almost surely, $r_N$ eventually lies below this bound, and
Proposition~\ref{thm:rates}(b) implies $\VDRS(\hat x_N^*)=0$.
\end{proof}

The corollary does not say how large $N_0$ is, since $N_0$ depends on the
observations, so it cannot be used to plan the sample size before the data
are collected.

\subsection{Value of additional observations}%
\label{app:finite-batches}

This subsection expands Remark~\ref{rem:finite-batches}.
Let $b$ further observations cost $C(b)$, in the units of $f$.
For finite $\mS=\{s_1,\ldots,s_n\}$, we treat the distributionally robust
decision as required and place a Dirichlet prior on the unknown
distribution only to value the data.
Under the Perks prior $\operatorname{Dirichlet}(1/n,\ldots,1/n)$
\citep{decampos2011prior}, the predictive distribution after $N$
observations is $\tilde P_N=(N\hat P_N+\mathbf 1/n)/(N+1)$.
A batch is described by its count vector $\nu\in\N_0^n$ with
$\nu_1+\cdots+\nu_n=b$, which has a Dirichlet-multinomial probability
$w_N(\nu)$, and $\tilde P_{N+b}(\nu)$ denotes the predictive distribution of
the pooled sample.
Let $x_{\mathrm R}$ be the current distributionally robust decision and
$x_{\mathrm R}(\nu)$ the distributionally robust decision for the set built
from the pooled sample, with ties broken by a fixed rule.
The batch saves
\[
 \EG_N(b)=\sum_\nu w_N(\nu)\bigl[\EEV(\tilde P_{N+b}(\nu),x_{\mathrm R})
 -\EEV(\tilde P_{N+b}(\nu),x_{\mathrm R}(\nu))\bigr]
\]
in expectation and pays off if $\EG_N(b)>C(b)$.
This saving assumes that the distributionally robust decision is required
both now and after the batch.
Otherwise, the stochastic optimizer under $\tilde P_N$ saves
$m_{\tilde P_N}(x_{\mathrm R})$ at once, without collecting data.

In variant~(D) of the capacity example (Section~\ref{sec:capacity-example}),
the robust capacity is 40 units, and switching to 60 units would save
$6.57$ in expectation under $\tilde P_N$.
Under the requirement, batches of 5 and 10 observations never change the
capacity, so they are worth nothing.
A batch of 20 changes the capacity to 60 with predictive probability $0.17$
and saves $1.42$ in expectation, so it is worth at most $0.071$ per
observation.
Without the requirement, one would switch to 60 units at once, and the same
batch would then lower the expected cost by only about $0.03$ in total.
The saving of $1.42$ thus arises mainly because the batch permits a switch
that is already favorable under $\tilde P_N$.

Valuing data by the guarantee, as \citet{bertsimas2018robustsaa} do, needs
no prior.
By Proposition~\ref{prop:dvdi-guaranteed}(b), the guarantee decreases by at
least $\DVDI_N$ in the limit if $P^*\in\mP_N$.
A single observation can, however, raise it.
In variant~(D), one more observation of 120 raises $\DRP_N$ from $78.79$ to
$80.09$.

\end{document}